\documentclass[a4paper,11pt]{report}
\usepackage{amsmath,amssymb,amsthm,esint,setspace}
\usepackage[margin=1.2in]{geometry}
\usepackage{hyperref}
\numberwithin{equation}{section}
\newtheorem{thm}{Theorem}
\newtheorem{lemma}[thm]{Lemma}
\newtheorem{prop}[thm]{Proposition}

\author{Amirreza Harandi and Roger Moser}
\title{\LARGE A Sesquiharmonic Map Flow from Three-Dimensional Compact Manifolds}

\begin{document}
\hypersetup{pageanchor=false}
\maketitle
\hypersetup{pageanchor=true}

\clearpage
\begin{center}
    \bfseries Abstract
\end{center}

We study the gradient flow associated with a sesquiharmonic energy functional defined as the geometric mean of the Dirichlet energy and the squared $L^2$-norm of the covariant Hessian. We derive the corresponding Euler–Lagrange equation and investigate the smoothness and limiting behaviour of the associated gradient flow from closed three-dimensional Riemannian manifolds into closed Riemannian manifolds. Since the coefficients of the evolution equation depend on the evolving map through its energies, we distinguish between nondegenerate and degenerate regimes. In the nondegenerate regime, we establish smoothness of the solution and show that smooth solutions can be continued as long as both energies remain bounded above and below by positive constants. In the degenerate regime, under a suitable topological assumption on the initial map, we prove that if the squared $L^2$-norm of the covariant Hessian has zero lower limit at a finite time, then concentration of the critical $L^3$-energy of the differential cannot occur. Consequently, the flow converges in $C^2$ to a smooth totally geodesic map. We also investigate the regime in which the Dirichlet energy has zero lower limit at a finite time, proving convergence in $L^2$ to a constant map. Finally, we establish topological conditions that prevent the Dirichlet energy from vanishing.

\section{Introduction}

Let $(M^m,g)$ and $(N^n,h)$ be smooth compact Riemannian
manifolds without boundary. For a smooth map
$u:M\to N$, the Dirichlet energy is defined by
\begin{equation}
E_0(u):=\frac12\int_M |Du|^2\,dv_g.
\label{harmonic energy}
\end{equation}
Its critical points are called harmonic maps and
satisfy the Euler--Lagrange equation
\begin{equation}
\Delta u=0,
\label{E-L harmonic}
\end{equation}
where $\Delta u=\operatorname{tr}_g\nabla Du$ denotes
the tension field of $u$, also commonly written
as $\tau(u)$. Here $\nabla$ denotes the connection
induced on the appropriate tensor bundles over
$M$ by the Levi-Civita connections of $M$ and $N$.

If $N$ is isometrically embedded in a Euclidean
space $\mathbb R^\ell$, the harmonic map equation
can equivalently be written in extrinsic form as
\[
\Delta^E u+A(u)(Du,Du)=0,
\]
where $\Delta^E$ is the Laplace--Beltrami
operator of $(M,g)$ acting componentwise on
$\mathbb R^\ell$-valued maps, and $A$ denotes
the second fundamental form with the
corresponding sign convention.

The associated harmonic map heat flow is
\begin{equation}
\begin{cases}
\partial_tu-\Delta^Eu=A(u)(Du,Du),\\
u(\cdot,0)=u_0.
\end{cases}
\label{hmf}
\end{equation}
The systematic study of this evolution equation
goes back to Eells and Sampson
\cite{eells1964harmonic}, who established
global smooth existence under the assumption
that the target manifold has nonpositive
sectional curvature. In the case of a
two-dimensional closed domain and an
arbitrary compact target, Struwe
\cite{struwe1985evolution} established
global existence of weak solutions, with
smoothness away from finitely many
singular space-time points.

A natural higher-order analogue of harmonic
maps is provided by biharmonic maps, defined
as critical points of the intrinsic bienergy
\begin{equation}
E_2(u):=\frac12\int_M|\Delta u|^2\,dv_g.
\label{biharmonic energy}
\end{equation}
The corresponding Euler--Lagrange equation,
derived by Jiang \cite{jiang19862}, is
\begin{equation}
\Delta^2u-
R^N(Du(e_i),\Delta u)Du(e_i)=0,
\label{E-L biharmonic}
\end{equation}
where $R^N$ is the Riemann curvature tensor
of $N$, $\{e_i\}$ is a local orthonormal
frame on $M$, and $\Delta^2u$ denotes the
rough Laplacian of the tension field.
Jiang also proved that, when $M$ is compact
and $N$ has nonpositive sectional curvature,
every intrinsic biharmonic map is harmonic.

Another natural second-order energy is
\[
F_2(u):=\frac{1}{2}\int_M|\nabla Du|^2\,dv_g.
\]
This functional involves the full covariant
Hessian of the map rather than only its
trace. Although $E_2(u)$ and $F_2$ are closely related,
they have different properties regarding
the control of second derivatives.
Indeed, by the Cauchy--Schwarz inequality,
\[
    E_{2}(u)\leq mF_2(u),
\]
whereas the converse estimate does not
hold in general. In particular, a harmonic
map has vanishing $E_2$ but need not
be totally geodesic, and hence may have
positive $F_2$. Thus, unlike $E_2$,
$F_2$ directly controls the full covariant
Hessian $\nabla Du$. This provides a
natural motivation for our choice of the
second-order functional, particularly in
the analysis of the degenerating regime
$F_2(u(t))\to0$. See Section~\ref{Degenrate Regime} for more details.

The variational properties of $F_2$ were
studied by Moser \cite{moser2008variational},
in particular for maps defined on domains
in Euclidean space.

Related geometric evolution equations have also been studied extensively.
Relevant developments include the
biharmonic map heat flow
\cite{lamm2004heat,moser2005blowup,lamm2004biharmonic},
the extrinsic polyharmonic map heat flow
\cite{gastel2006extrinsic}, the Yang--Mills
flow \cite{struwe1994asymptotic}, and the
Willmore flow \cite{kuwert2002gradient}.

A further class of maps interpolating between
harmonic and biharmonic maps is obtained
by considering linear combinations of the
Dirichlet energy and the intrinsic bienergy.
Critical points of such functionals are
known as interpolating sesquiharmonic maps.
They have been studied by Branding
\cite{branding2020interpolating,branding2020some}.
In earlier work~\cite{harandi2026sesquiharmonic}, we studied
the corresponding sesquiharmonic map flow
from compact Riemannian surfaces into
general compact targets, including its
smoothness properties and the behaviour
near singularities.

Throughout this paper, we assume that $(M,g)$ is
a connected, closed, three-dimensional Riemannian
manifold and that $(N,h)$ is a closed Riemannian
manifold. Here, closed means compact and without
boundary. No orientability assumption is imposed
on either manifold, and the dimension of $N$ is
arbitrary. All manifolds and Riemannian metrics
are assumed to be smooth.

We introduce and investigate a functional defined
by the geometric mean of the Dirichlet energy and
the squared $L^2$-norm of the covariant Hessian:
\begin{equation}\label{F_ses}
\begin{aligned}
F_{\mathrm{ses}}(u)
&:=
\left(\frac12\int_M|Du|^2\,dv_g\right)^{1/2}
\left(\frac12\int_M|\nabla Du|^2\,dv_g\right)^{1/2}.
\end{aligned}
\end{equation}
To the best of our knowledge, this functional
has not previously been studied in the context
of geometric variational problems for maps
between Riemannian manifolds.

Unlike the usual sesquiharmonic energy, which
is a linear combination of two energies with
prescribed coefficients, the functional
\eqref{F_ses} couples the two energies
multiplicatively. Consequently, its
Euler--Lagrange equation involves coefficients
determined by the energies of the map itself.
This gives rise to a nonlocal geometric
evolution equation whose coefficients are
spatially constant but depend on time through
the evolving solution.

An additional motivation comes from the scaling
properties of \eqref{F_ses}. Under spatial
rescaling in Euclidean coordinates with
scaling factor $r$, the Dirichlet energy
scales as $r^{m-2}$, whereas $F_2$ scales
as $r^{m-4}$. Hence their geometric mean
scales as $r^{m-3}$. In particular, dimension
three is the critical dimension for this
functional. This makes the study of maps
from three-dimensional Riemannian manifolds
especially natural and suggests a connection
with scale-invariant quantities such as
the $L^3$-norm of the differential.

We derive the Euler--Lagrange equation
of \eqref{F_ses} in
Lemma~\ref{Euler-Lagrange-general} and
investigate its associated gradient flow.
In the regime where both $E_0(u)$ and
$F_2(u)$ are positive, the coefficients
$\delta_1(u)$ and $\delta_2(u)$ in
\eqref{general-sesqui-Euler-Lagrange}
depend on the global energies of the map.
A fundamental distinction from the
constant-coefficient sesquiharmonic map flow
is that these coefficients may become
unbounded or degenerate when one of the
energies approaches zero.

Moreover, the principal fourth-order term
arising from the variation of $F_2$ is
expressed in terms of
$\operatorname{div}^{\nabla}(\Delta Du)$.
The precise definition of the covariant
divergence and the resulting evolution
equation are given in
Section~\ref{Preliminaries and Derivation of the Flow Equation}.

Our analysis is organised around three
possible regimes, distinguished by the
behaviour of the two energies.

First, we consider the nondegenerate regime,
where both $E_0(u)$ and $F_2(u)$ remain
bounded above and away from zero. In this
case, the coefficients of the evolution
equation are uniformly controlled.
We establish higher regularity estimates
and show that a smooth solution can be
continued beyond a finite time as long as
this nondegeneracy condition persists;
see Theorem~\ref{higher regularity of sesquiharmonic map flow}.

Second, we investigate the regime where $\liminf_{t\to T}F_2(u(t))=0$
at a finite time $T$. Assuming that the initial map is not
null-homotopic, we show that the
Dirichlet energy remains bounded away
from zero near $T$, and that
$F_2(u(t))\to0$. This allows us to
analyse the degenerate evolution through
a suitable time reparametrisation.
We establish a local regularity criterion
based on the scale-invariant $L^3$-energy
of the differential: sufficiently small
local $L^3$-energy yields uniform
derivative bounds on a smaller parabolic
neighbourhood; see
Theorem~\ref{case2-small-energy-regularity}.

We then show that concentration of the
critical $L^3$-energy cannot occur at
the limiting time. Combining this result
with the local regularity estimates,
we prove that the flow converges in
$C^2(M)$ to a smooth totally geodesic
map. Thus, despite the degeneration of
the evolution equation, no spatial
concentration of critical $L^3$-energy
occurs in this regime; see
Theorem~\ref{case2-no-concentration}.
The geometric properties of the limiting
map are also discussed in connection
with the theory of totally geodesic maps;
see Proposition~\ref{case2-limit-totally-geodesic}
and Vilms~\cite{vilms1970totally}.

Finally, we consider the alternative
regime where $\liminf_{t\to T}E_0(u(t))=0$
at a finite time $T$. We prove that
the entire flow converges in $L^2(M)$
to a constant map; see
Proposition~\ref{case3-constant-limit}.
We also establish topological conditions
that exclude this degeneration.
In particular, the Dirichlet energy
remains uniformly positive if the
pullback by the initial map of a closed
$1$-form or $2$-form represents a
nonzero de Rham cohomology class;
see Proposition~\ref{prop:H1-H2-lower-bound}.
Without such assumptions, stronger
regularity of the convergence and the
possible formation of concentration
singularities remain open questions.

These results are summarised in the
following theorem, whose proof is
completed at the end of the paper.

\begin{thm}\label{main-alternatives}
Let $u_0\in C^\infty(M,N)$ satisfy
\[
    E_0(u_0)>0,\qquad F_2(u_0)>0,
\]
and let $u\in C^\infty(M\times[0,T),N)$
be a smooth solution of
\eqref{general-sesqui-flow} with
$u(\cdot,0)=u_0$, defined on its
maximal existence interval $[0,T)$.
Then at least one of the following
alternatives holds:

\begin{enumerate}
    \item $T=\infty$.

    \item $T<\infty$ and
    \[
        \liminf_{t\to T}F_2(u(t))=0.
    \]
    If $u_0$ is not null-homotopic,
    then
    \[
        \lim_{t\to T}F_2(u(t))=0,
    \]
    and there exists a smooth totally
    geodesic map $u_T:M\to N$ such that
    \[
        u(t)\to u_T
        \qquad\text{in }C^2(M)
        \quad\text{as }t\to T.
    \]

    \item $T<\infty$ and
    \[
        \liminf_{t\to T}E_0(u(t))=0.
    \]
    Then there exists a constant map
    $u_T:M\to N$ such that
    \[
        u(t)\to u_T
        \qquad\text{in }L^2(M)
        \quad\text{as }t\to T.
    \]
    This alternative cannot occur if
    there exists a closed $1$-form or
    $2$-form $\omega$ on $N$ such that
    \[
        [u_0^*\omega]\neq0
        \qquad\text{in }
        H_{\mathrm{dR}}^{\deg\omega}(M).
    \]
\end{enumerate}
\end{thm}

The functional \eqref{F_ses} thus leads to
a class of nonlocal, higher-order geometric
evolution equations. Its critical scaling
in dimension three, the possible
degeneration of its energy-dependent
coefficients, and the interaction between
topological constraints and singularity
formation constitute the principal
features of the present work.

\section{Preliminaries and Derivation of the Flow Equation}\label{Preliminaries and Derivation of the Flow Equation}

 Here, we introduce some notation and definitions that we use in the following.

Let $(M,g)$ be a three dimensional connected, closed Riemannian manifold, and let $(N,h)$ be a closed Riemannian manifold.
For a smooth map $u:M\to N$, we consider the vector
bundles
\[
    E_m=(T^*M)^{\otimes m}\otimes u^*TN,
    \qquad m\in\mathbb N\cup\{0\},
\]
where $E_0=u^*TN$. We equip these bundles with
their induced metrics and compatible connections,
all denoted by $\nabla$. Thus,
\[
    \nabla:\Gamma(E_m)\longrightarrow\Gamma(E_{m+1}).
\]

We first recall the notion of covariant divergence.
Let $E$ be a Riemannian vector bundle over $M$
equipped with a metric-compatible connection.
For an $E$-valued one-form
$B\in\Gamma(T^*M\otimes E)$, define
\[
    \operatorname{div}^{\nabla}B
    :=
    \sum_{i=1}^n(\nabla_{e_i}B)(e_i)
    \in\Gamma(E),
\]
where $\{e_i\}_{i=1}^n$ is a local orthonormal frame.
Here,
\[
    (\nabla_XB)(Y)
    =
    \nabla_X^E(B(Y))-B(\nabla_X^M Y).
\]
The definition is independent of the chosen
orthonormal frame, since it is obtained by taking
the metric trace of $\nabla B$.

We next justify the corresponding integration-by-parts
formula using the ordinary divergence theorem.
Let $V\in\Gamma(E)$, and define a one-form
$\theta\in\Omega^1(M)$ by
\[
    \theta(Y)=\langle B(Y),V\rangle_E.
\]
Let $X=\theta^\sharp$ be its metric dual. Then
$X$ is a smooth vector field on $M$.

At an arbitrary point $x\in M$, choose a local
orthonormal frame $\{e_i\}$ satisfying
$\nabla^M_{e_i}e_j=0$ at $x$. Using compatibility
of the connections with the metrics, we obtain

\[
\begin{aligned}
\operatorname{div}_g X
&=\sum_i g(\nabla^M_{e_i}X,e_i)
=\sum_i e_i\langle B(e_i),V\rangle_E\\
&=\sum_i\langle(\nabla_{e_i}B)(e_i),V\rangle_E
+\sum_i\langle B(e_i),\nabla_{e_i}V\rangle_E\\
&=\langle\operatorname{div}^{\nabla}B,V\rangle_E
+\langle B,\nabla V\rangle.
\end{aligned}
\]

Since $x$ was arbitrary and both sides are
intrinsically defined, this identity holds
throughout $M$.

As $M$ is closed, the
divergence theorem yields
\[
    \int_M\operatorname{div}_gX\,dv_g=0.
\]
Consequently,
\begin{equation}\label{eq:covariant-integration-by-parts}
    \int_M\langle B,\nabla V\rangle\,dv_g
    =
    -\int_M
    \langle\operatorname{div}^{\nabla}B,V\rangle_E
    \,dv_g.
\end{equation}

This motivates the definition of the formal
$L^2$-adjoint of $\nabla$:
\[
    \nabla^*:
    \Gamma(T^*M\otimes E)\longrightarrow\Gamma(E),
\]
given by
\[
    \nabla^*B=-\operatorname{div}^{\nabla}B.
\]
Thus \eqref{eq:covariant-integration-by-parts}
becomes
\begin{equation}\label{eq:connection-adjoint-identity}
    \int_M\langle\nabla V,B\rangle\,dv_g
    =
    \int_M\langle V,\nabla^*B\rangle\,dv_g.
\end{equation}

In particular, for $V\in\Gamma(E_m)$ we define
the connection Laplacian by
\[
    \Delta V:=-\nabla^*\nabla V.
\]
With this convention,
\[
    \int_M\langle V,\Delta V\rangle\,dv_g
    =
    -\int_M|\nabla V|^2\,dv_g.
\]

We shall also use the covariant Hessian of a
section $V\in\Gamma(E)$, defined by
\[
    (\nabla^2V)(X,Y)
    =
    \nabla_X\nabla_YV
    -\nabla_{\nabla_X^MY}V.
\]
Thus
\[
    \nabla^2V\in
    \Gamma(T^*M\otimes T^*M\otimes E).
\]

For
$A\in\Gamma(T^*M\otimes T^*M\otimes E)$,
we define the formal adjoint of the Hessian by
successively applying $\nabla^*$ to its covariant
tensor indices:
\[
    (\nabla^2)^*A:=\nabla^*(\nabla^*A).
\]
The first adjoint contracts the first covariant
index of $A$, producing an $E$-valued one-form,
while the second contracts the remaining index.
Equivalently,
\[
    (\nabla^2)^*A
    =
    \operatorname{div}^{\nabla}
    \bigl(\operatorname{div}^{\nabla}_1A\bigr),
\]
where
\[
    (\operatorname{div}^{\nabla}_1A)(Y)
    :=
    \sum_i(\nabla_{e_i}A)(e_i,Y).
\]
In covariant index notation, this reads
\[
    (\nabla^2)^*A
    =
    \nabla^j\nabla^i A_{ij},
    \qquad A_{ij}=A(e_i,e_j),
\]
where the covariant derivatives act on all
tensor indices.

Applying \eqref{eq:connection-adjoint-identity}
twice, first with the bundle $T^*M\otimes E$
and then with $E$, gives
\[
\begin{aligned}
    \int_M\langle A,\nabla^2V\rangle\,dv_g
    &=
    \int_M\langle\nabla^*A,\nabla V\rangle\,dv_g\\
    &=
    \int_M\langle(\nabla^2)^*A,V\rangle\,dv_g.
\end{aligned}
\]
In particular, for $V,W\in\Gamma(E)$,
\[
    \int_M\langle\nabla^2V,\nabla^2W\rangle\,dv_g
    =
    \int_M
    \langle(\nabla^2)^*\nabla^2V,W\rangle\,dv_g.
\]
Consequently, the fourth-order operator
$(\nabla^2)^*\nabla^2$ is formally self-adjoint
and nonnegative on sections of $E$.

We define a smooth cut-off function $\eta$ with the following properties
\begin{equation}\label{cut-off function}
\begin{aligned}
     &\eta\in C^\infty(M),\; \eta\geq0,\; \eta\equiv1\; \text{on}\; B_R^M(x_0),\\
     \; &\eta\equiv 0\; \text{on}\; M\setminus B_{2R}^M(x_0),||D\eta||_{L^\infty}\leq \frac{c}{R},||D^2\eta||_{L^\infty}\leq \frac{c}{R^2}
    \end{aligned}
\end{equation}
for $R<i_M$.

We use the letter $c$ as a generic constant that possibly depends on $M,N, u_0$, and other data.

 The following estimates are due to T. Lamm~\cite{lamm2004biharmonic}.
  \begin{equation} \label{p-1} 
\begin{aligned}
\left|(\nabla \Delta u-\Delta D u)\left(X_1\right)\right| & \leq c\left(|D u|^3+|D u|\right)\left|X_1\right| \\
\end{aligned}
\end{equation}
\begin{equation}\label{p-2}
\begin{aligned}
\left|(\nabla \Delta D u-\Delta \nabla D u)\left(X_1, X_2\right)\right| & \leq c\left(|D u|^2|\nabla D u|+|\nabla D u|+|D u|^4+|D u|\right)\left|X_1\right|\left|X_2\right|
\end{aligned}
 \end{equation}
\begin{equation}\label{p-3}
\begin{aligned}
\left|\left(\Delta \nabla^2 D u-\nabla \Delta \nabla D u\right)\left(X_1, X_2, X_3\right)\right| \leq & c\left(|D u|^2\left|\nabla^2 D u\right|+\left|\nabla^2 D u\right|+|D u|^3|\nabla D u|\right. \\
& \left.+|D u||\nabla D u|^2+|\nabla D u|\right)\left|X_1\right|\left|X_2\right|\left|X_3\right|
\end{aligned}
\end{equation}
\begin{equation}\label{p-4}
\left|\left(\nabla \Delta D u-\nabla^2 \Delta u\right)\left(X_1, X_2\right)\right| \leq c\left(|D u|^4+|D u|^2|\nabla D u|+|\nabla D u|+|D u|\right)\left|X_1\right|\left|X_2\right| .
\end{equation}
We prove three more estimates which is useful in the following

\begin{lemma}
For every smooth map $u:M\to N$, the following
commutator estimates hold
\begin{equation}\label{p-5}
\begin{aligned}
&|\nabla\Delta^2u-\Delta\nabla\Delta u|\\
&\quad\leq
c\bigl(
|Du|^3|\Delta u|
+|Du||\nabla Du||\Delta u|\\
&\qquad\qquad
+|\nabla\Delta u|
+|Du|^2|\nabla\Delta u|
\bigr).
\end{aligned}
\end{equation}

\begin{equation}\label{p-6}
\begin{aligned}
&|\Delta^2Du-\Delta\nabla\Delta u|\\
&\quad\leq
c\bigl(
|Du|^2|\nabla^2Du|
+|Du||\nabla Du|^2\\
&\qquad\qquad
+|Du|^3|\nabla Du|
+|Du|^5\\
&\qquad\qquad
+|\nabla^2Du|
+|\nabla Du|+|Du|
\bigr).
\end{aligned}
\end{equation}

\begin{equation}\label{p-7}
\begin{aligned}
&|\Delta^2u-
\operatorname{div}^{\nabla}(\Delta Du)|\\
&\quad\leq
c\bigl(
|Du|^4
+|Du|^2|\nabla Du|\\
&\qquad\qquad
+|\nabla Du|+|Du|
\bigr).
\end{aligned}
\end{equation}
Here $c$ depends only on the geometries of $M$ and $N$.
\end{lemma}

\begin{proof}
We first prove \eqref{p-5}. Fix a point $x\in M$
and choose a local orthonormal frame $\{e_i\}$
satisfying
\[
\nabla^M_{e_i}e_j(x)=0.
\]
Let $X\in T_xM$ and extend it locally so that
$\nabla^M X(x)=0$.

Since $\Delta u$ is a section of $u^*TN$, we have
\[
\operatorname{div}^{\nabla}(\nabla\Delta u)
=\Delta^2u.
\]
Consequently, at $x$,
\[
\begin{aligned}
&(\Delta\nabla\Delta u-\nabla\Delta^2u)(X)\\
&\quad=
\sum_i\Big[
(\nabla^2(\nabla\Delta u))(e_i,e_i,X)
-
(\nabla^2(\nabla\Delta u))(X,e_i,e_i)
\Big].
\end{aligned}
\]

For any vector fields $Y,Z$ on $M$, the curvature
identity for the pullback connection gives
\[
\begin{aligned}
&(\nabla(\nabla\Delta u))(Y,Z)
-
(\nabla(\nabla\Delta u))(Z,Y)\\
&\qquad=
R^N(Du(Y),Du(Z))\Delta u.
\end{aligned}
\]
Taking a covariant derivative and contracting,
we obtain
\[
\begin{aligned}
&(\Delta\nabla\Delta u-\nabla\Delta^2u)(X)\\
&\quad=
\sum_i\Big[
(\nabla^2(\nabla\Delta u))(e_i,X,e_i)
-
(\nabla^2(\nabla\Delta u))(X,e_i,e_i)
\Big]\\
&\qquad+
\sum_i\nabla_{e_i}
\bigl(
R^N(Du(e_i),Du(X))\Delta u
\bigr).
\end{aligned}
\]

Commuting the first two covariant derivatives
in the first summation yields
\[
\begin{aligned}
&(\Delta\nabla\Delta u-\nabla\Delta^2u)(X)\\
&\quad=
\sum_i
\bigl(
R_1(e_i,X)(\nabla\Delta u)
\bigr)(e_i)\\
&\qquad+
\sum_i\nabla_{e_i}
\bigl(
R^N(Du(e_i),Du(X))\Delta u
\bigr),
\end{aligned}
\]
where $R_1$ denotes the curvature of the
induced connection on $T^*M\otimes u^*TN$.

The curvature identity for this bundle gives
\[
\begin{aligned}
&\bigl(
R_1(e_i,X)(\nabla\Delta u)
\bigr)(e_i)\\
&\quad=
R^N(Du(e_i),Du(X))
(\nabla\Delta u)(e_i)\\
&\qquad-
(\nabla\Delta u)(R^M(e_i,X)e_i).
\end{aligned}
\]
Since the curvature tensors of $M$ and $N$
are bounded, we have
\[
\begin{aligned}
&\left|
\sum_i
\bigl(
R_1(e_i,X)(\nabla\Delta u)
\bigr)(e_i)
\right|\\
&\qquad\leq
c(1+|Du|^2)|\nabla\Delta u||X|.
\end{aligned}
\]

For the remaining term, the covariant product
rule gives
\[
\begin{aligned}
&\nabla_{e_i}
\bigl(
R^N(Du(e_i),Du(X))\Delta u
\bigr)\\
&\quad=
(\nabla_{Du(e_i)}R^N)
(Du(e_i),Du(X))\Delta u\\
&\qquad+
R^N((\nabla Du)(e_i,e_i),Du(X))
\Delta u\\
&\qquad+
R^N(Du(e_i),(\nabla Du)(e_i,X))
\Delta u\\
&\qquad+
R^N(Du(e_i),Du(X))
\nabla_{e_i}\Delta u,
\end{aligned}
\]
at the chosen point $x$.

Using the boundedness of $R^N$ and
$\nabla R^N$, we conclude that
\[
\begin{aligned}
&\left|
\sum_i\nabla_{e_i}
\bigl(
R^N(Du(e_i),Du(X))\Delta u
\bigr)
\right|\\
&\quad\leq
c\bigl(
|Du|^3|\Delta u|
+|Du||\nabla Du||\Delta u|\\
&\qquad\qquad
+|Du|^2|\nabla\Delta u|
\bigr)|X|.
\end{aligned}
\]

Combining these estimates and taking the
supremum over all unit vectors $X\in T_xM$
proves \eqref{p-5}.

We next prove \eqref{p-6}.
The symmetry of $\nabla Du$ and the curvature
identity for the induced connection on
$T^*M\otimes u^*TN$ give

\begin{equation}\label{exact-commutator-Du}
\begin{aligned}
(\nabla\Delta u-\Delta Du)(X)
&=\sum_i\bigl(R_1(X,e_i)Du\bigr)(e_i)\\
&=\sum_iR^N(Du(X),Du(e_i))Du(e_i)
-Du\left(\sum_iR^M(X,e_i)e_i\right).
\end{aligned}
\end{equation}

Observe that
\[
\begin{aligned}
\Delta^2Du-\Delta\nabla\Delta u
=
-\Delta(\nabla\Delta u-\Delta Du).
\end{aligned}
\]
We therefore apply the Laplacian on
$T^*M\otimes u^*TN$ to both sides of
\eqref{exact-commutator-Du}.

For the target-curvature contribution,
the product rule yields
\[
\begin{aligned}
&\left|
\Delta\left(
R^N(Du(\cdot),Du(e_i))Du(e_i)
\right)
\right|\\
&\quad\leq
c\bigl(
|Du|^2|\nabla^2Du|
+|Du||\nabla Du|^2\\
&\qquad\qquad
+|Du|^3|\nabla Du|
+|Du|^5
\bigr).
\end{aligned}
\]
Indeed, when both derivatives fall on the
factors of $Du$, the resulting terms are
bounded by
\[
c\bigl(
|Du|^2|\nabla^2Du|
+|Du||\nabla Du|^2
\bigr).
\]
When derivatives fall on the curvature tensor
$R^N$, the resulting terms are bounded by
\[
c\bigl(
|Du|^3|\nabla Du|
+|Du|^5
\bigr),
\]
using the boundedness of $R^N$ and its first
two covariant derivatives.

For the domain-curvature contribution, the
product rule gives
\[
\begin{aligned}
&\left|
\Delta\left(
Du\left(\sum_iR^M(\cdot,e_i)e_i\right)
\right)
\right|\\
&\quad\leq
c\bigl(
|\nabla^2Du|
+|\nabla Du|
+|Du|
\bigr),
\end{aligned}
\]
because $R^M$ and its first two covariant
derivatives are bounded on the compact
manifold $M$.

Combining these estimates establishes
\eqref{p-6}.

Finally, we prove \eqref{p-7}.
Since $\Delta u$ is a section of $u^*TN$,
we have
\[
\Delta^2u
=
\operatorname{div}^{\nabla}(\nabla\Delta u).
\]
Therefore,
\[
\begin{aligned}
&\Delta^2u-
\operatorname{div}^{\nabla}(\Delta Du)=
\operatorname{div}^{\nabla}
(\nabla\Delta u-\Delta Du).
\end{aligned}
\]

Taking the covariant divergence of
\eqref{exact-commutator-Du}, we obtain

\[
\begin{aligned}
\Delta^2u-\operatorname{div}^{\nabla}(\Delta Du)
&=\operatorname{div}^{\nabla}
\left(R^N(Du(\cdot),Du(e_i))Du(e_i)\right)\\
&\quad-\operatorname{div}^{\nabla}
\left(Du\left(\sum_iR^M(\cdot,e_i)e_i\right)\right).
\end{aligned}
\]

For the target-curvature contribution,
the covariant product rule gives
\[
\begin{aligned}
&\left|
\operatorname{div}^{\nabla}
\left(
R^N(Du(\cdot),Du(e_i))Du(e_i)
\right)
\right|\\
&\quad\leq
c\bigl(
|Du|^4+|Du|^2|\nabla Du|
\bigr).
\end{aligned}
\]
Here the term $|Du|^4$ arises when the
derivative falls on $R^N$, while the
remaining terms arise when it falls on
one of the factors of $Du$.

For the domain-curvature contribution,
we obtain
\[
\begin{aligned}
&\left|
\operatorname{div}^{\nabla}
\left(
Du\left(\sum_iR^M(\cdot,e_i)e_i\right)
\right)
\right|\\
&\quad\leq
c\bigl(|\nabla Du|+|Du|\bigr),
\end{aligned}
\]
using the boundedness of $R^M$ and
$\nabla R^M$.

Combining these inequalities gives
\[
\begin{aligned}
&|\Delta^2u-
\operatorname{div}^{\nabla}(\Delta Du)|\\
&\quad\leq
c\bigl(
|Du|^4+|Du|^2|\nabla Du|
+|\nabla Du|+|Du|
\bigr),
\end{aligned}
\]
which proves \eqref{p-7} and completes
the proof.
\end{proof}

We will frequently use the following three-dimensional interpolation estimates.
For a related estimate on surfaces, see Struwe~\cite{struwe1985evolution}.

\begin{lemma}
For any $v\in W^{1,2}(\mathbb{R}^3)$, we have
$v\in L^3(\mathbb{R}^3)$ and
\begin{equation}\label{G-N ineq}
    \|v\|_{L^3(\mathbb{R}^3)}^2
    \leq C\|v\|_{L^2(\mathbb{R}^3)}
    \|Dv\|_{L^2(\mathbb{R}^3)}.
\end{equation}
Moreover, on $M$ if $v\in W^{1,2}(M)$, then
\begin{equation}\label{G-N ineq for compact manifolds}
    \|v\|_{L^3(M)}^2
    \leq C\|v\|_{L^2(M)}\|Dv\|_{L^2(M)}
    +C\|v\|_{L^2(M)}^2.
\end{equation}
\end{lemma}

\begin{proof}
If $v\in W^{1,2}(\mathbb{R}^3)$, then $|v|^2\in
W^{1,1}(\mathbb{R}^3)$. By the Sobolev inequality,
\[
    \big\||v|^2\big\|_{L^{3/2}(\mathbb{R}^3)}
    \leq C\big\|\nabla |v|^2\big\|_{L^1(\mathbb{R}^3)}.
\]
Since
\[
    \big\||v|^2\big\|_{L^{3/2}(\mathbb{R}^3)}
    =\|v\|_{L^3(\mathbb{R}^3)}^2
\]
and
\[
    \big\|\nabla |v|^2\big\|_{L^1(\mathbb{R}^3)}
    \leq 2\|v\|_{L^2(\mathbb{R}^3)}
    \|Dv\|_{L^2(\mathbb{R}^3)},
\]
\eqref{G-N ineq} follows.

If $M$ is compact and closed, the Sobolev inequality gives
\[
    \big\||v|^2\big\|_{L^{3/2}(M)}
    \leq C\left(
    \big\|\nabla |v|^2\big\|_{L^1(M)}
    +\big\||v|^2\big\|_{L^1(M)}
    \right).
\]
Using
\[
    \big\|\nabla |v|^2\big\|_{L^1(M)}
    \leq 2\|v\|_{L^2(M)}\|Dv\|_{L^2(M)}
\]
and
\[
    \big\||v|^2\big\|_{L^1(M)}
    =\|v\|_{L^2(M)}^2,
\]
we obtain
\[
    \|v\|_{L^3(M)}^2
    \leq C\|v\|_{L^2(M)}\|Dv\|_{L^2(M)}
    +C\|v\|_{L^2(M)}^2.
\]
\end{proof}

We also state the following well known inequalities without proof, as it will be used frequently in what follows.

\begin{lemma}\label{lemma:trace_estimates}
Let
$u:M\rightarrow N$ be a smooth map. Then the following pointwise
estimates hold
\[
|\Delta u|^2
\leq
m\,|\nabla Du|^2,
\]
\[
|\nabla\Delta u|^2
\leq
m\,|\nabla^2Du|^2,
\]
and
\[
|\Delta Du|^2
\leq
m\,|\nabla^2Du|^2.
\]
Consequently,
\begin{equation}\label{lalacian-Hessian comparison}
\|\Delta u\|_{L^2(M)}
\leq
\sqrt{m}\,\|\nabla Du\|_{L^2(M)},
\end{equation}
\begin{equation}\label{gradiant of laplacian comparison with 3rd derivative}
\|\nabla\Delta u\|_{L^2(M)}
\leq
\sqrt{m}\,\|\nabla^2Du\|_{L^2(M)},
\end{equation}
and
\begin{equation}\label{laplacian of du comparison with 3rd derivative of u}
\|\Delta Du\|_{L^2(M)}
\leq
\sqrt{m}\,\|\nabla^2Du\|_{L^2(M)}.
\end{equation}
\end{lemma}

We now derive the Euler--Lagrange equation associated with the functional $F_{\mathrm{ses}}$ and the corresponding $L^2$-gradient flow.

\begin{lemma}\label{Euler-Lagrange-general}
Suppose
$u:M\to N$ is smooth and $E_0(u),F_2(u)>0$.
The Euler--Lagrange equation associated with
$F_{\mathrm{ses}}$ is
\begin{equation}\label{general-sesqui-Euler-Lagrange}
\begin{aligned}
0
&=
\delta_1(u)\Delta u
-\delta_2(u)
\left(
(\nabla^2)^*(\nabla Du)
+
R^N\bigl((\nabla Du)(e_i,e_j),Du(e_i)\bigr)Du(e_j)
\right)\\
&=
\delta_1(u)\Delta u
-\delta_2(u)
\left(
\operatorname{div}^{\nabla}(\Delta Du)
+
R^N\bigl((\nabla Du)(e_i,e_j),Du(e_i)\bigr)Du(e_j)
\right),
\end{aligned}
\end{equation}
where 
\[
\delta_1(u)
=
\sqrt{\frac{F_2(u)}{E_0(u)}},
\qquad
\delta_2(u)
=
\sqrt{\frac{E_0(u)}{F_2(u)}}.
\]

Repeated indices are summed over a local orthonormal
frame $\{e_i\}$.

The corresponding evolution equation, with the time
normalisation used in this paper, is
\begin{equation}\label{general-sesqui-flow}
\begin{aligned}
\partial_tu
&=
\delta_1(u)\Delta u
-\delta_2(u)
\left(
(\nabla^2)^*(\nabla Du)
+
R^N\bigl((\nabla Du)(e_i,e_j),Du(e_i)\bigr)Du(e_j)
\right)\\
&=
\delta_1(u)\Delta u
-\delta_2(u)
\left(
\operatorname{div}^{\nabla}(\Delta Du)
+
R^N\bigl((\nabla Du)(e_i,e_j),Du(e_i)\bigr)Du(e_j)
\right).
\end{aligned}
\end{equation}
\end{lemma}

\begin{proof}
Let $u_s:M\to N$ be a smooth variation of $u$, with
$u_s|_{s=0}=u$, and denote its variation field by
\[
    V=\left.\partial_su_s\right|_{s=0}
    \in\Gamma(u^*TN).
\]
Let $\{e_i\}$ be a local orthonormal frame on $M$.

The first variation of the Dirichlet energy is
\[
    \left.\frac{d}{ds}E_0(u_s)\right|_{s=0}
    =
    -\int_M\langle\Delta u,V\rangle\,dv_g.
\]

We next compute the first variation of $F_2$.
Since the domain metric is independent of $s$,
\[
    \left.\frac{d}{ds}F_2(u_s)\right|_{s=0}
    =
    \int_M
    \left\langle
    \left.\nabla_{\partial_s}(\nabla Du_s)\right|_{s=0},
    \nabla Du
    \right\rangle\,dv_g.
\]

Fix a point $x\in M$ and choose the orthonormal frame
so that $\nabla^M_{e_i}e_j=0$ at $x$. Extend the frame
independently of the variation parameter $s$.
Using the curvature identity for the pullback connection,
we obtain

\[
\begin{aligned}
\left.\nabla_{\partial_s}
\bigl((\nabla Du_s)(e_i,e_j)\bigr)\right|_{s=0}
&=\left.\nabla_{\partial_s}\nabla_{e_i}Du_s(e_j)\right|_{s=0}\\
&=\nabla_{e_i}\nabla_{e_j}V
+R^N(V,Du(e_i))Du(e_j)\\
&=(\nabla^2V)(e_i,e_j)
+R^N(V,Du(e_i))Du(e_j).
\end{aligned}
\]

Consequently,
\[
\begin{aligned}
\left.\frac{d}{ds}F_2(u_s)\right|_{s=0}
={}&
\int_M\langle\nabla^2V,\nabla Du\rangle\,dv_g\\
&+
\int_M
\left\langle
R^N(V,Du(e_i))Du(e_j),
(\nabla Du)(e_i,e_j)
\right\rangle\,dv_g.
\end{aligned}
\]

By the formal-adjoint identity established in Section 2,
\[
\begin{aligned}
\int_M\langle\nabla^2V,\nabla Du\rangle\,dv_g
&=
\int_M
\langle V,(\nabla^2)^*(\nabla Du)\rangle\,dv_g\\
&=
\int_M
\langle V,\operatorname{div}^{\nabla}(\Delta Du)
\rangle\,dv_g.
\end{aligned}
\]
Indeed,
\[
\begin{aligned}
(\nabla^2)^*(\nabla Du)
&=
\operatorname{div}^{\nabla}
\bigl(\operatorname{div}^{\nabla}_1(\nabla Du)\bigr)\\
&=
\operatorname{div}^{\nabla}(\Delta Du).
\end{aligned}
\]

For the curvature term, the symmetries of $R^N$ give
\[
\begin{aligned}
&\left\langle
R^N(V,Du(e_i))Du(e_j),
(\nabla Du)(e_i,e_j)
\right\rangle\\
&\quad=
\left\langle
R^N\bigl((\nabla Du)(e_i,e_j),Du(e_j)\bigr)
Du(e_i),V
\right\rangle.
\end{aligned}
\]
Since $(\nabla Du)(e_i,e_j)$ is symmetric in
$i$ and $j$, summation yields
\[
\begin{aligned}
&\sum_{i,j}
R^N\bigl((\nabla Du)(e_i,e_j),Du(e_j)\bigr)
Du(e_i)\\
&\quad=
\sum_{i,j}
R^N\bigl((\nabla Du)(e_i,e_j),Du(e_i)\bigr)
Du(e_j).
\end{aligned}
\]

Thus
\[
\begin{aligned}
\left.\frac{d}{ds}F_2(u_s)\right|_{s=0}
=
\int_M\Big\langle V,\,
&(\nabla^2)^*(\nabla Du)\\
&+
R^N\bigl((\nabla Du)(e_i,e_j),Du(e_i)\bigr)
Du(e_j)
\Big\rangle\,dv_g.
\end{aligned}
\]

Finally, differentiating
$F_{\mathrm{ses}}(u)=\sqrt{E_0(u)F_2(u)}$,
we obtain
\[
\begin{aligned}
\delta F_{\mathrm{ses}}(u)[V]
={}&
\frac12\delta_1(u)\,\delta E_0(u)[V]
+
\frac12\delta_2(u)\,\delta F_2(u)[V]\\
={}&
-\frac12\int_M
\Big\langle V,\,
\delta_1(u)\Delta u\\
&\qquad-
\delta_2(u)
\left[
(\nabla^2)^*(\nabla Du)
+
R^N\bigl((\nabla Du)(e_i,e_j),Du(e_i)\bigr)
Du(e_j)
\right]
\Big\rangle\,dv_g.
\end{aligned}
\]
Since $V$ is arbitrary, the fundamental lemma of
the calculus of variations gives
\eqref{general-sesqui-Euler-Lagrange}.
The corresponding negative-gradient evolution,
with the chosen time normalisation, is
\eqref{general-sesqui-flow}.
\end{proof}

We next show that the sesqui-harmonic energy is
non-increasing along the flow.

\begin{lemma}\label{energy decreasing for sesqui-harmonic map}
Let
$u\in C^\infty(M\times[0,T),N)$ be a solution of
\eqref{general-sesqui-flow}, with
$E_0(u(t)),F_2(u(t))>0$ for all $t\in[0,T)$.
Then, for every $t\in[0,T)$,
\begin{equation}
    F_{\mathrm{ses}}(u(t))
    +
    \frac12\int_0^t\int_M
    |\partial_su|^2\,dv_g\,ds
    =
    F_{\mathrm{ses}}(u_0).
\end{equation}
In particular, $F_{\mathrm{ses}}$ is non-increasing
along the flow.
\end{lemma}

\begin{proof}
Differentiating $F_{\mathrm{ses}}$ along the flow
and using the first variation derived above, we obtain
\[
\begin{aligned}
\frac{d}{dt}F_{\mathrm{ses}}(u(t))
&=
-\frac12\delta_1(u)
\int_M
\langle\partial_tu,\Delta u\rangle\,dv_g\\
&\quad+
\frac12\delta_2(u)
\int_M
\Bigl\langle
\partial_tu,
(\nabla^2)^*(\nabla Du)
+
R^N\bigl(
(\nabla Du)(e_i,e_j),Du(e_i)
\bigr)Du(e_j)
\Bigr\rangle\,dv_g.
\end{aligned}
\]

By the evolution equation
\eqref{general-sesqui-flow},
\[
\begin{aligned}
&(\nabla^2)^*(\nabla Du)
+
R^N\bigl(
(\nabla Du)(e_i,e_j),Du(e_i)
\bigr)Du(e_j)=
\frac{\delta_1(u)}{\delta_2(u)}\Delta u
-
\frac{1}{\delta_2(u)}\partial_tu.
\end{aligned}
\]

Substituting this identity gives

\[
\begin{aligned}
\frac{d}{dt}F_{\mathrm{ses}}(u(t))
&=-\frac12\delta_1(u)\int_M
\langle\partial_tu,\Delta u\rangle\,dv_g
+\frac12\delta_1(u)\int_M
\langle\partial_tu,\Delta u\rangle\,dv_g\\
&\quad-\frac12\int_M|\partial_tu|^2\,dv_g.
\end{aligned}
\]

The first two terms cancel, and consequently
\[
    \frac{d}{dt}F_{\mathrm{ses}}(u(t))
    =
    -\frac12\int_M|\partial_tu|^2\,dv_g.
\]

Integrating over the interval $[0,t]$ yields
\[
    F_{\mathrm{ses}}(u(t))
    +
    \frac12\int_0^t\int_M
    |\partial_su|^2\,dv_g\,ds
    =
    F_{\mathrm{ses}}(u_0),
\]
which completes the proof.
\end{proof}

The evolution equation
\eqref{general-sesqui-flow} is a
fourth-order quasilinear parabolic system
in the regime where $E_0(u)$ and
$F_2(u)$ are strictly positive.
Although its principal coefficient
depends nonlocally on the solution
through these energies, the coefficient
functionals are smooth in sufficiently
regular function spaces.
For an abstract approach to local existence and uniqueness via maximal
regularity, see Amann~\cite{amann2005quasilinear}.
For locally defined quasilinear parabolic equations of even order on
closed manifolds, see Mantegazza and Martinazzi~\cite{mantegazza2012note}.
Applying the abstract theory here requires checking its hypotheses
for the nonlocal coefficients in \eqref{general-sesqui-flow}.

In the following, we consider smooth
solutions of \eqref{general-sesqui-flow}
on their intervals of existence and
investigate their regularity and
possible degeneration.

\section{Nondegenerate Regime}
In this section, we consider the nondegenerate regime. Let $u\in C^\infty(M\times[0,T),N)$ be a solution of \eqref{general-sesqui-flow}, where $T<\infty$, and assume that there exist positive constants $c$ and $C$ such that
\[
c\leq E_0(u(t)),F_2(u(t))\leq C
\]
for all $t\in[0,T)$. Under these assumptions, the coefficients $\delta_1(u)$ and $\delta_2(u)$ remain uniformly bounded above and away from zero, allowing us to establish the higher-order estimates needed for the regularity analysis. These assumptions will be in force throughout this section unless stated otherwise.

\begin{lemma}\label{lemma for D3u-L2 estimate}
There exists a constant $C>0$, independent
of $T$, such that
\[
    \int_0^T\int_M|\nabla^2Du|^2\,dv_g\,dt
    \leq C(1+T).
\]
\end{lemma}

\begin{proof}
By integration by parts we obtain

\[
\begin{aligned}
\int_M|\nabla^2Du|^2\,dv_g
&=-\int_M\langle\nabla Du,\Delta\nabla Du\rangle\,dv_g\\
&=-\int_M\langle\nabla Du,\nabla\Delta Du\rangle\,dv_g
-\int_M\langle\nabla Du,\Delta\nabla Du-\nabla\Delta Du\rangle\,dv_g\\
&\leq-\int_M\langle\nabla Du,\nabla\Delta Du\rangle\,dv_g
+\int_M|\nabla Du|\,|\Delta\nabla Du-\nabla\Delta Du|\,dv_g.
\end{aligned}
\]

 And the commutator estimate
\eqref{p-2}, gives
\[
\begin{aligned}
\int_M|\nabla^2Du|^2\,dv_g
&\leq
-\int_M
\langle\nabla Du,\nabla\Delta Du\rangle\,dv_g\\
&\quad+
C\int_M|Du|^2|\nabla Du|^2\,dv_g
+C\int_M|\nabla Du|^2\,dv_g\\
&\quad+
C\int_M|Du|^4|\nabla Du|\,dv_g
+C\int_M|Du||\nabla Du|\,dv_g.
\end{aligned}
\]

Applying integration by parts once more gives
\[
\begin{aligned}
-\int_M
\langle\nabla Du,\nabla\Delta Du\rangle\,dv_g
&=
\int_M
\langle\Delta Du,\Delta Du\rangle\,dv_g.
\end{aligned}
\]
Consequently,
\begin{equation}\label{eq:D3-preliminary}
\begin{aligned}
\int_M|\nabla^2Du|^2\,dv_g
&\leq
\int_M|\Delta Du|^2\,dv_g\\
&\quad+
C\int_M|Du|^2|\nabla Du|^2\,dv_g
+C\int_M|\nabla Du|^2\,dv_g\\
&\quad+
C\int_M|Du|^4|\nabla Du|\,dv_g
+C\int_M|Du||\nabla Du|\,dv_g.
\end{aligned}
\end{equation}

Next, by the commutator estimate \eqref{p-1},
\[
\begin{aligned}
\int_M|\Delta Du|^2\,dv_g
&\leq
\int_M
\langle\nabla\Delta u,\Delta Du\rangle\,dv_g\\
&\quad+
C\int_M|Du|^3|\Delta Du|\,dv_g
+C\int_M|Du||\Delta Du|\,dv_g.
\end{aligned}
\]

Using Young's inequality and the pointwise estimate
\[
    |\Delta Du|^2\leq3|\nabla^2Du|^2,
\]
we obtain, for every $\epsilon>0$,

\begin{equation}\label{eq:D3-Laplacian-estimate}
\begin{aligned}
\int_M|\Delta Du|^2\,dv_g
&\leq \int_M\langle\nabla\Delta u,\Delta Du\rangle\,dv_g
+\epsilon\int_M|\nabla^2Du|^2\,dv_g\\
&\quad+C_\epsilon\int_M|Du|^6\,dv_g
+C_\epsilon\int_M|Du|^2\,dv_g.
\end{aligned}
\end{equation}

By the integration-by-parts,
\[
\begin{aligned}
\int_M
\langle\nabla\Delta u,\Delta Du\rangle\,dv_g
&=
-\int_M
\langle\Delta u,
\operatorname{div}^{\nabla}(\Delta Du)
\rangle\,dv_g.
\end{aligned}
\]

Rearranging \eqref{general-sesqui-flow}, and using
$\delta_1(u)\delta_2(u)=1$, yields
\[
\begin{aligned}
\operatorname{div}^{\nabla}(\Delta Du)
={}&
\delta_1(u)^2\Delta u
-\delta_1(u)\partial_tu\\
&-
R^N\bigl(
(\nabla Du)(e_i,e_j),Du(e_i)
\bigr)Du(e_j).
\end{aligned}
\]

Substituting this expression, we obtain

\[
\begin{aligned}
&-\int_M\langle\Delta u,\operatorname{div}^{\nabla}(\Delta Du)\rangle\,dv_g\\
&=-\delta_1(u)^2\int_M|\Delta u|^2\,dv_g
+\delta_1(u)\int_M\langle\Delta u,\partial_tu\rangle\,dv_g\\
&\quad+\int_M\Bigl\langle\Delta u,
R^N\bigl((\nabla Du)(e_i,e_j),Du(e_i)\bigr)Du(e_j)
\Bigr\rangle\,dv_g.
\end{aligned}
\]

Since $\delta_1(u)$ is uniformly bounded above
and below by positive constants, Young's inequality
and the estimate
$|\Delta u|^2\leq3|\nabla Du|^2$ imply

\[
\begin{aligned}
&-\int_M\langle\Delta u,\operatorname{div}^{\nabla}(\Delta Du)\rangle\,dv_g\\
&\leq C\int_M|\partial_tu|^2\,dv_g
+C\int_M|\nabla Du|^2\,dv_g
+C\int_M|\nabla Du|^2|Du|^2\,dv_g.
\end{aligned}
\]

Combining this estimate with
\eqref{eq:D3-Laplacian-estimate} and
\eqref{eq:D3-preliminary}, we conclude that
\[
\begin{aligned}
\int_M|\nabla^2Du|^2\,dv_g
&\leq
\epsilon\int_M|\nabla^2Du|^2\,dv_g
+C\int_M|\partial_tu|^2\,dv_g\\
&\quad+
C_\epsilon\int_M|Du|^6\,dv_g
+C\int_M|Du|^2|\nabla Du|^2\,dv_g\\
&\quad+
C\int_M|Du|^4|\nabla Du|\,dv_g
+C\int_M|\nabla Du|^2\,dv_g\\
&\quad+
C\int_M|Du||\nabla Du|\,dv_g
+C_\epsilon\int_M|Du|^2\,dv_g.
\end{aligned}
\]

By the nondegeneracy assumptions, the quantities
$\|Du\|_{L^2(M)}$ and $\|\nabla Du\|_{L^2(M)}$
are uniformly bounded. Moreover, by Sobolev embedding
on the compact three dimensional manifold and Kato's
inequality,
\begin{equation}\label{L6 du}
    \|Du\|_{L^6(M)}
    \leq
    C\left(
    \|Du\|_{L^2(M)}
    +\|\nabla Du\|_{L^2(M)}
    \right)
    \leq C.
\end{equation}

In particular,
\[
    \int_M|Du|^6\,dv_g\leq C,
\]
and, by the Cauchy--Schwarz inequality,
\[
    \int_M|Du||\nabla Du|\,dv_g\leq C.
\]

We next estimate the remaining nonlinear terms.
By Hölder's inequality and
\eqref{G-N ineq for compact manifolds}, applied
to $|\nabla Du|$, together with Kato's inequality and \eqref{L6 du},
we obtain

\[
\begin{aligned}
\int_M|Du|^2|\nabla Du|^2\,dv_g
&\leq\|Du\|_{L^6(M)}^2\|\nabla Du\|_{L^3(M)}^2\\
&\leq C\left(\|\nabla Du\|_{L^2(M)}\|\nabla^2Du\|_{L^2(M)}
+\|\nabla Du\|_{L^2(M)}^2\right)\\
&\leq\epsilon\int_M|\nabla^2Du|^2\,dv_g+C_\epsilon.
\end{aligned}
\]

Similarly, by Hölder's inequality,
\[
\begin{aligned}
&\int_M|Du|^4|\nabla Du|\,dv_g\leq
\|Du\|_{L^6(M)}^4
\|\nabla Du\|_{L^3(M)}\\
&\leq
C\left(
\|\nabla Du\|_{L^2(M)}^{1/2}
\|\nabla^2Du\|_{L^2(M)}^{1/2}
+\|\nabla Du\|_{L^2(M)}
\right)\\
&\leq
C_\epsilon
+\epsilon\int_M|\nabla^2Du|^2\,dv_g.
\end{aligned}
\]

Substituting these estimates into the previous
inequality, and choosing $\epsilon>0$ sufficiently
small, we absorb the terms involving
$\int_M|\nabla^2Du|^2\,dv_g$ into the left-hand
side. Thus,
\[
    \int_M|\nabla^2Du|^2\,dv_g
    \leq
    C+C\int_M|\partial_tu|^2\,dv_g.
\]

Finally, integrating over $[0,T)$ and applying
Lemma~\ref{energy decreasing for sesqui-harmonic map},
we obtain
\[
\begin{aligned}
\int_0^T\int_M|\nabla^2Du|^2\,dv_g\,dt
&\leq
CT
+C\int_0^T\int_M|\partial_tu|^2\,dv_g\,dt\leq C(1+T).
\end{aligned}
\]
This completes the proof.
\end{proof}

\begin{lemma}\label{lemma for D4u- L2 estimate}
There exists a constant $C>0$, independent
of $T$, such that
\begin{equation}
    \int_0^T\int_M|\nabla^3Du|^2\,dv_g\,dt
    \leq C(1+T).
\end{equation}
\end{lemma}

\begin{proof}
Throughout the proof, the constants may depend on
the geometries of $M$ and $N$ and the bounds in the
hypotheses, but are independent of $t$.

By integration by parts, we have
\[
\int_M|\nabla^3Du|^2\,dv_g
=
-\int_M
\langle\nabla^2Du,\Delta\nabla^2Du\rangle\,dv_g.
\]
Using \eqref{p-3}, we obtain

\[
\begin{aligned}
\int_M|\nabla^3Du|^2\,dv_g
&\leq-\int_M\langle\nabla^2Du,\nabla\Delta\nabla Du\rangle\,dv_g
+C\int_M|\nabla^2Du|^2|Du|^2\,dv_g\\
&\quad+C\int_M|\nabla^2Du|^2\,dv_g
+C\int_M|Du|^3|\nabla Du||\nabla^2Du|\,dv_g\\
&\quad+C\int_M|Du||\nabla Du|^2|\nabla^2Du|\,dv_g
+C\int_M|\nabla Du||\nabla^2Du|\,dv_g.
\end{aligned}
\]

Indeed, the commutator term is estimated using
\[
\begin{aligned}
-\left\langle\nabla^2Du,
\Delta\nabla^2Du-\nabla\Delta\nabla Du
\right\rangle\leq
|\nabla^2Du|
|\Delta\nabla^2Du-\nabla\Delta\nabla Du|.
\end{aligned}
\]

Integrating by parts in the first term gives
\[
\begin{aligned}
&-\int_M
\langle\nabla^2Du,\nabla\Delta\nabla Du\rangle
\,dv_g=
\int_M|\Delta\nabla Du|^2\,dv_g.
\end{aligned}
\]
Consequently,

\begin{equation}\label{D4-estimate-first}
\begin{aligned}
\int_M|\nabla^3Du|^2\,dv_g
&\leq \int_M|\Delta\nabla Du|^2\,dv_g
+C\int_M|\nabla^2Du|^2|Du|^2\,dv_g\\
&\quad+C\int_M|\nabla^2Du|^2\,dv_g
+C\int_M|Du|^3|\nabla Du||\nabla^2Du|\,dv_g\\
&\quad+C\int_M|Du||\nabla Du|^2|\nabla^2Du|\,dv_g
+C\int_M|\nabla Du||\nabla^2Du|\,dv_g.
\end{aligned}
\end{equation}

Next, by \eqref{p-2} and the triangle inequality,
\[
\begin{aligned}
|\Delta\nabla Du|
&\leq
|\nabla\Delta Du|+
C\bigl(
|Du|^2|\nabla Du|+|\nabla Du|
+|Du|^4+|Du|
\bigr).
\end{aligned}
\]
Squaring and applying Young's inequality, for every
$\epsilon>0$ we obtain
\[
\begin{aligned}
|\Delta\nabla Du|^2
\leq
(1+\epsilon)|\nabla\Delta Du|^2+
C_\epsilon\bigl(
|Du|^4|\nabla Du|^2
+|\nabla Du|^2
+|Du|^8+|Du|^2
\bigr).
\end{aligned}
\]
Integrating over $M$ gives
\[
\begin{aligned}
\int_M|\Delta\nabla Du|^2\,dv_g
&\leq
(1+\epsilon)
\int_M|\nabla\Delta Du|^2\,dv_g\\
&\quad+
C_\epsilon\int_M
\bigl(
|Du|^4|\nabla Du|^2
+|\nabla Du|^2\\
&\qquad\qquad
+|Du|^8+|Du|^2
\bigr)\,dv_g.
\end{aligned}
\]

Thus,

\begin{equation}\label{D4-estimate-second}
\begin{aligned}
\int_M|\Delta\nabla Du|^2\,dv_g
&\leq (1+\epsilon)\int_M|\nabla\Delta Du|^2\,dv_g
+C_\epsilon\int_M|Du|^4|\nabla Du|^2\,dv_g\\
&\quad+C_\epsilon\int_M|\nabla Du|^2\,dv_g
+C_\epsilon\int_M|Du|^8\,dv_g
+C_\epsilon\int_M|Du|^2\,dv_g.
\end{aligned}
\end{equation}

We now estimate $\int_M|\nabla\Delta Du|^2$.
Integration by parts yields

\[
\begin{aligned}
\int_M|\nabla\Delta Du|^2\,dv_g
&=-\int_M\langle\Delta^2Du,\Delta Du\rangle\,dv_g
=-\int_M\langle\Delta\nabla\Delta u,\Delta Du\rangle\,dv_g\\
&\quad-\int_M\langle\Delta^2Du-\Delta\nabla\Delta u,\Delta Du\rangle\,dv_g.
\end{aligned}
\]

Applying \eqref{p-6}, we obtain

\[
\begin{aligned}
\int_M|\nabla\Delta Du|^2\,dv_g
&\leq-\int_M\langle\Delta\nabla\Delta u,\Delta Du\rangle\,dv_g\\
&\quad+C\int_M|\Delta Du|\bigl(
|Du|^2|\nabla^2Du|+|Du||\nabla Du|^2
+|Du|^3|\nabla Du|\\
&\qquad\qquad\quad
+|Du|^5+|\nabla^2Du|+|\nabla Du|+|Du|
\bigr)\,dv_g.
\end{aligned}
\]

By \eqref{p-5},

\[
\begin{aligned}
&-\int_M\langle\Delta\nabla\Delta u,\Delta Du\rangle\,dv_g\leq-\int_M\langle\nabla\Delta^2u,\Delta Du\rangle\,dv_g\\
&\qquad+C\int_M|\Delta Du|\bigl(
|Du|^3|\Delta u|+|Du||\nabla Du||\Delta u|\\
&\qquad\qquad\qquad
+|\nabla\Delta u|+|Du|^2|\nabla\Delta u|
\bigr)\,dv_g.
\end{aligned}
\]

Using the integration by parts, we have
\[
\begin{aligned}
&-\int_M
\langle\nabla\Delta^2u,\Delta Du\rangle\,dv_g=
\int_M
\left\langle
\Delta^2u,
\operatorname{div}^{\nabla}(\Delta Du)
\right\rangle\,dv_g.
\end{aligned}
\]

We now use \eqref{p-7}. Since
\[
\begin{aligned}
\left\langle
\Delta^2u,\operatorname{div}^{\nabla}(\Delta Du)
\right\rangle=
|\operatorname{div}^{\nabla}(\Delta Du)|^2+
\left\langle
\Delta^2u-\operatorname{div}^{\nabla}(\Delta Du),
\operatorname{div}^{\nabla}(\Delta Du)
\right\rangle,
\end{aligned}
\]
it follows that

\[
\begin{aligned}
&\int_M\left\langle\Delta^2u,
\operatorname{div}^{\nabla}(\Delta Du)\right\rangle\,dv_g\\
&\quad\leq\int_M|\operatorname{div}^{\nabla}(\Delta Du)|^2\,dv_g\\
&\qquad+C\int_M|\operatorname{div}^{\nabla}(\Delta Du)|
\bigl(|Du|^4+|Du|^2|\nabla Du|
+|\nabla Du|+|Du|\bigr)\,dv_g.
\end{aligned}
\]

By Young's inequality,

\[
\begin{aligned}
&\int_M\left\langle\Delta^2u,
\operatorname{div}^{\nabla}(\Delta Du)\right\rangle\,dv_g\\
&\quad\leq C\int_M|\operatorname{div}^{\nabla}(\Delta Du)|^2\,dv_g\\
&\qquad+C\int_M\bigl(
|Du|^8+|Du|^4|\nabla Du|^2
+|\nabla Du|^2+|Du|^2\bigr)\,dv_g.
\end{aligned}
\]

Combining the preceding estimates, and applying
the trace inequalities from
Lemma~\ref{lemma:trace_estimates}, we obtain

\begin{equation}\label{D4-estimate-third}
\begin{aligned}
\int_M|\nabla\Delta Du|^2\,dv_g
&\leq C\int_M|\operatorname{div}^{\nabla}(\Delta Du)|^2\,dv_g
+C\int_M|Du|^2|\nabla^2Du|^2\,dv_g\\
&\quad+C\int_M|Du|^3|\nabla Du||\nabla^2Du|\,dv_g
+C\int_M|Du||\nabla Du|^2|\nabla^2Du|\,dv_g\\
&\quad+C\int_M|Du|^5|\nabla^2Du|\,dv_g
+C\int_M|Du|^4|\nabla Du|^2\,dv_g\\
&\quad+C\int_M|Du|^8\,dv_g
+C\int_M|\nabla^2Du|^2\,dv_g\\
&\quad+C\int_M|\nabla Du||\nabla^2Du|\,dv_g
+C\int_M|Du||\nabla^2Du|\,dv_g\\
&\quad+C\int_M\bigl(|\nabla Du|^2+|Du|^2\bigr)\,dv_g.
\end{aligned}
\end{equation}

Here we have used
\[
|\Delta u|\leq C|\nabla Du|,
\qquad
|\Delta Du|+|\nabla\Delta u|
\leq C|\nabla^2Du|.
\]

We now estimate the nonlinear terms.
The assumptions on $E_0(u)$ and $F_2(u)$ imply
\[
\|Du\|_{L^2(M)}
+\|\nabla Du\|_{L^2(M)}
\leq C.
\]
By Sobolev embedding on the compact
three dimensional manifold, together with
Kato's inequality, we have
\begin{equation}\label{D4-Sobolev-bounds}
\begin{aligned}
\|Du\|_{L^6(M)}&\leq C,\\
\|\nabla Du\|_{L^6(M)}
&\leq C(1+\|\nabla^2Du\|_{L^2(M)}),\\
\|\nabla^2Du\|_{L^6(M)}
&\leq C\bigl(
\|\nabla^3Du\|_{L^2(M)}
+\|\nabla^2Du\|_{L^2(M)}
\bigr).
\end{aligned}
\end{equation}

First, using Hölder's inequality and
\eqref{G-N ineq for compact manifolds},
we obtain, for every $\epsilon>0$,
\[
\begin{aligned}
\int_M|Du|^2|\nabla^2Du|^2\,dv_g
&\leq
\|Du\|_{L^6}^2
\|\nabla^2Du\|_{L^3}^2\\
&\leq
C\|\nabla^2Du\|_{L^2}
\|\nabla^3Du\|_{L^2}+
C\|\nabla^2Du\|_{L^2}^2\\
&\leq
\epsilon\int_M|\nabla^3Du|^2\,dv_g+
C_\epsilon\int_M|\nabla^2Du|^2\,dv_g.
\end{aligned}
\]
In the following, we shall use this estimate
repeatedly.

By Young's inequality,
\[
\begin{aligned}
\int_M|Du|^3|\nabla Du||\nabla^2Du|\,dv_g\leq
\frac12\int_M|Du|^4|\nabla Du|^2\,dv_g+
\frac12\int_M|Du|^2|\nabla^2Du|^2\,dv_g.
\end{aligned}
\]

For the first term on the right-hand side,
Hölder's inequality and \eqref{D4-Sobolev-bounds}
give
\[
\begin{aligned}
\int_M|Du|^4|\nabla Du|^2\,dv_g
&\leq
\|Du\|_{L^6}^4\|\nabla Du\|_{L^6}^2\\
&\leq
C\left(
1+\int_M|\nabla^2Du|^2\,dv_g
\right).
\end{aligned}
\]
Consequently,
\[
\begin{aligned}
&\int_M|Du|^3|\nabla Du||\nabla^2Du|\,dv_g\\
&\quad\leq
\epsilon\int_M|\nabla^3Du|^2\,dv_g+
C_\epsilon\left(
1+\int_M|\nabla^2Du|^2\,dv_g
\right).
\end{aligned}
\]

We next consider
\[
\int_M|Du||\nabla Du|^2|\nabla^2Du|\,dv_g.
\]
By Young's inequality,
\[
\begin{aligned}
&\int_M|Du||\nabla Du|^2|\nabla^2Du|\,dv_g\\
&\quad\leq
\epsilon\int_M|\nabla Du|^4\,dv_g+
C_\epsilon\int_M|Du|^2|\nabla^2Du|^2\,dv_g.
\end{aligned}
\]

To estimate the fourth power of $\nabla Du$,
we use the integration-by-parts formula
on the bundle $T^*M\otimes u^*TN$.
Since $\nabla Du\in\Gamma(T^*M\otimes T^*M\otimes u^*TN)$ and $M$
has no boundary, we obtain
\[
\begin{aligned}
\int_M|\nabla Du|^4\,dv_g
&=
\int_M
\left\langle
\nabla Du,|\nabla Du|^2\nabla Du
\right\rangle\,dv_g\\
&=
-\int_M
\left\langle
Du,\operatorname{div}_1^\nabla
\bigl(|\nabla Du|^2\nabla Du\bigr)
\right\rangle\,dv_g.
\end{aligned}
\]

By the product rule and metric
compatibility of the induced connection,
\[
\begin{aligned}
\nabla_{e_i}
\bigl(|\nabla Du|^2\nabla Du\bigr)=
2\left\langle
\nabla_{e_i}(\nabla Du),\nabla Du
\right\rangle\nabla Du+
|\nabla Du|^2\nabla_{e_i}(\nabla Du).
\end{aligned}
\]
Consequently,
\[
\left|
\operatorname{div}_1^\nabla
\bigl(|\nabla Du|^2\nabla Du\bigr)
\right|
\leq
C|\nabla Du|^2|\nabla^2Du|.
\]
It follows that
\[
\begin{aligned}
\int_M|\nabla Du|^4\,dv_g
&\leq
C\int_M
|Du||\nabla Du|^2|\nabla^2Du|\,dv_g\\
&\leq
C\epsilon\int_M|\nabla Du|^4\,dv_g+
C_\epsilon
\int_M|Du|^2|\nabla^2Du|^2\,dv_g.
\end{aligned}
\]
Choosing $\epsilon>0$ sufficiently small
and absorbing the first term on the right,
we conclude that
\[
\int_M|\nabla Du|^4\,dv_g
\leq
C\int_M|Du|^2|\nabla^2Du|^2\,dv_g.
\]

Choosing $\epsilon>0$ sufficiently small
and absorbing the resulting term, we conclude
that
\[
\begin{aligned}
&\int_M|Du||\nabla Du|^2|\nabla^2Du|\,dv_g\\
&\quad\leq
C\int_M|Du|^2|\nabla^2Du|^2\,dv_g\\
&\quad\leq
\epsilon\int_M|\nabla^3Du|^2\,dv_g+
C_\epsilon\int_M|\nabla^2Du|^2\,dv_g.
\end{aligned}
\]

Next, Hölder's inequality and
\eqref{D4-Sobolev-bounds} yield
\[
\begin{aligned}
\int_M|Du|^5|\nabla^2Du|\,dv_g
&\leq
\|Du\|_{L^6}^5
\|\nabla^2Du\|_{L^6}\\
&\leq
C\left(
\|\nabla^3Du\|_{L^2}
+\|\nabla^2Du\|_{L^2}
\right)\\
&\leq
\epsilon\int_M|\nabla^3Du|^2\,dv_g+
C_\epsilon\left(
1+\int_M|\nabla^2Du|^2\,dv_g
\right).
\end{aligned}
\]

We next estimate $\int_M|Du|^8\,dv_g$.
Applying the Sobolev embedding
$W^{1,2}(M)\hookrightarrow L^4(M)$
to $|Du|^2$, and using Kato's inequality,
we obtain
\[
\begin{aligned}
\left(\int_M|Du|^8\,dv_g\right)^{1/2}
&\leq
C\left(
\int_M|Du|^4\,dv_g
+
\int_M|D(|Du|^2)|^2\,dv_g
\right)\\
&\leq
C\left(
\int_M|Du|^4\,dv_g
+
\int_M|Du|^2|\nabla Du|^2\,dv_g
\right).
\end{aligned}
\]
Consequently, by Hölder's inequality,
\[
\begin{aligned}
\int_M|Du|^8\,dv_g
&\leq
C\left(\int_M|Du|^4\,dv_g\right)^2+
C\left(\int_M|Du|^2|\nabla Du|^2\,dv_g\right)^2\\
&\leq
C\left(\int_M|Du|^4\,dv_g\right)^2+
C\left(\int_M|Du|^6\,dv_g\right)^{2/3}
\left(\int_M|\nabla Du|^3\,dv_g\right)^{4/3}.
\end{aligned}
\]

By \eqref{L6 du}, the integrals of $|Du|^4$
and $|Du|^6$ are uniformly bounded. Moreover,
applying \eqref{G-N ineq for compact manifolds}
to $|\nabla Du|$ and using Kato's inequality,
we have
\[
\begin{aligned}
\left(\int_M|\nabla Du|^3\,dv_g\right)^{4/3}
&=
\|\nabla Du\|_{L^3(M)}^4\\
&\leq
C\left(
\|\nabla Du\|_{L^2(M)}^2
\|\nabla^2Du\|_{L^2(M)}^2
+
\|\nabla Du\|_{L^2(M)}^4
\right)\\
&\leq
C\left(
1+\int_M|\nabla^2Du|^2\,dv_g
\right).
\end{aligned}
\]
Therefore,
\[
\int_M|Du|^8\,dv_g
\leq
C+C\int_M|\nabla^2Du|^2\,dv_g.
\]

The remaining lower-order terms satisfy

\[
\begin{aligned}
&\int_M|\nabla Du||\nabla^2Du|\,dv_g
+\int_M|Du||\nabla^2Du|\,dv_g\\
&\quad+\int_M\bigl(|\nabla Du|^2+|Du|^2\bigr)\,dv_g
\leq C\left(1+\int_M|\nabla^2Du|^2\,dv_g\right).
\end{aligned}
\]

by Hölder's and Young's inequalities
and the uniform $L^2$ bounds.

Combining these estimates with
\eqref{D4-estimate-first},
\eqref{D4-estimate-second}, and
\eqref{D4-estimate-third}, we conclude that
\[
\begin{aligned}
\int_M|\nabla^3Du|^2\,dv_g
&\leq
C\int_M
|\operatorname{div}^{\nabla}(\Delta Du)|^2\,dv_g\\
&\quad+
\epsilon\int_M|\nabla^3Du|^2\,dv_g+
C_\epsilon\int_M|\nabla^2Du|^2\,dv_g
+C_\epsilon.
\end{aligned}
\]
Choosing $\epsilon>0$ sufficiently small,
we absorb the second term on the right hand
side into the left hand side to obtain
\begin{equation}\label{D4-main-estimate}
\begin{aligned}
\int_M|\nabla^3Du|^2\,dv_g
&\leq
C\int_M
|\operatorname{div}^{\nabla}(\Delta Du)|^2\,dv_g+
C\int_M|\nabla^2Du|^2\,dv_g+C.
\end{aligned}
\end{equation}

It remains to estimate the first integral on
the right hand side using the evolution equation.

Rearranging \eqref{general-sesqui-flow}
and using $\delta_1(u)\delta_2(u)=1$,
we obtain
\[
\begin{aligned}
\operatorname{div}^{\nabla}(\Delta Du)
={}&
\delta_1(u)^2\Delta u
-\delta_1(u)\partial_tu\\
&-
R^N\bigl(
(\nabla Du)(e_i,e_j),Du(e_i)
\bigr)Du(e_j).
\end{aligned}
\]

Since the hypotheses imply that
$\delta_1(u)$ is uniformly bounded,
we obtain
\[
\begin{aligned}
\int_M
|\operatorname{div}^{\nabla}(\Delta Du)|^2\,dv_g
\leq
C\int_M|\partial_tu|^2\,dv_g+
C\int_M|\Delta u|^2\,dv_g+
C\int_M|\nabla Du|^2|Du|^4\,dv_g.
\end{aligned}
\]

By Lemma~\ref{lemma:trace_estimates},
\[
\int_M|\Delta u|^2\,dv_g
\leq
C\int_M|\nabla Du|^2\,dv_g
\leq C.
\]
Furthermore, as established above,
\[
\begin{aligned}
\int_M|\nabla Du|^2|Du|^4\,dv_g
&\leq
C\left(
1+\int_M|\nabla^2Du|^2\,dv_g
\right).
\end{aligned}
\]

Consequently,
\[
\begin{aligned}
\int_M
|\operatorname{div}^{\nabla}(\Delta Du)|^2\,dv_g
&\leq
C\int_M|\partial_tu|^2\,dv_g+
C\int_M|\nabla^2Du|^2\,dv_g+C.
\end{aligned}
\]

Substituting this into \eqref{D4-main-estimate}
gives
\[
\begin{aligned}
\int_M|\nabla^3Du|^2\,dv_g
&\leq
C\int_M|\partial_tu|^2\,dv_g+
C\int_M|\nabla^2Du|^2\,dv_g+C.
\end{aligned}
\]

Finally, integrating over $[0,T)$ and applying
Lemma~\ref{energy decreasing for sesqui-harmonic map}
and Lemma~\ref{lemma for D3u-L2 estimate},
we obtain
\[
\begin{aligned}
\int_0^T\int_M|\nabla^3Du|^2\,dv_g\,dt
&\leq
C\int_0^T\int_M|\partial_tu|^2\,dv_g\,dt+
C\int_0^T\int_M|\nabla^2Du|^2\,dv_g\,dt
+CT\\
&\leq C(1+T).
\end{aligned}
\]
This completes the proof.
\end{proof}

\begin{lemma}\label{lemma for euclidean D4u- L2 estimate}
There exists a constant $C>0$, independent
of $T$, such that
\begin{equation}
\label{euclidean D4u pointwise estimate}
    \int_M|D^4u|^2\,dv_g
    \leq
    C\int_M|\nabla^3Du|^2\,dv_g+C
\end{equation}
for every $t\in[0,T)$. Consequently,
\begin{equation}
\label{euclidean D4u spacetime estimate}
    \int_0^T\int_M|D^4u|^2\,dv_g\,dt
    \leq C(1+T).
\end{equation}
Here $D^4u$ denotes the fourth covariant derivative
of $u$, regarded as an $\mathbb{R}^\ell$-valued map
through a fixed isometric embedding
$N\hookrightarrow\mathbb{R}^\ell$, using the
Levi-Civita connection on $M$ and the Euclidean
connection on $\mathbb{R}^\ell$.
\end{lemma}

\begin{proof}
Following Lamm~\cite{lamm2001biharmonischer},
the identities relating the ambient Euclidean
and intrinsic covariant derivatives, obtained
using the nearest-point projection onto $N$,
give
\[
\begin{aligned}
|D^4u|^2
\leq C\bigl(
|\nabla^3Du|^2
+|Du|^2|\nabla^2Du|^2+|\nabla Du|^4
+|Du|^4|\nabla Du|^2
+|Du|^8
\bigr).
\end{aligned}
\]
The same estimate holds on a general Riemannian
domain.

By the uniform bounds on $E_0(u)$ and $F_2(u)$,
together with the estimates established in the proof of
Lemma~\ref{lemma for D4u- L2 estimate},
we have
\[
\begin{aligned}
&\int_M
\bigl(
|Du|^2|\nabla^2Du|^2
+|\nabla Du|^4
+|Du|^4|\nabla Du|^2
+|Du|^8
\bigr)\,dv_g\\
&\quad\leq
\epsilon\int_M|\nabla^3Du|^2\,dv_g
+
C_\epsilon\int_M|\nabla^2Du|^2\,dv_g
+C_\epsilon
\end{aligned}
\]
for every $\epsilon>0$.

Consequently,
\begin{equation}\label{euclidean D4u preliminary estimate}
\begin{aligned}
\int_M|D^4u|^2\,dv_g
&\leq
C\int_M|\nabla^3Du|^2\,dv_g+
C\int_M|\nabla^2Du|^2\,dv_g+C.
\end{aligned}
\end{equation}

We next estimate the remaining lower-order term.
Since $M$ has no boundary, integration
by parts gives
\[
\begin{aligned}
\int_M|\nabla^2Du|^2\,dv_g
&=
-\int_M
\langle\Delta\nabla Du,\nabla Du\rangle\,dv_g\\
&\leq
\left(\int_M|\Delta\nabla Du|^2\,dv_g\right)^{1/2}
\left(\int_M|\nabla Du|^2\,dv_g\right)^{1/2}.
\end{aligned}
\]
Since $\Delta\nabla Du$ is a contraction of
$\nabla^3Du$, the Cauchy--Schwarz inequality
implies
\[
    |\Delta\nabla Du|^2
    \leq 3|\nabla^3Du|^2.
\]
Therefore,
\begin{equation}\label{interpolation nabla2Du nabla3Du}
\begin{aligned}
\int_M|\nabla^2Du|^2\,dv_g
&\leq
C\left(\int_M|\nabla^3Du|^2\,dv_g\right)^{1/2}
\left(\int_M|\nabla Du|^2\,dv_g\right)^{1/2}\\
&\leq
\epsilon\int_M|\nabla^3Du|^2\,dv_g
+C_\epsilon,
\end{aligned}
\end{equation}
where we used the uniform bound on $F_2(u(t))$
and Young's inequality.

Substituting this estimate into
\eqref{euclidean D4u preliminary estimate},
we conclude that
\[
    \int_M|D^4u|^2\,dv_g
    \leq
    C\int_M|\nabla^3Du|^2\,dv_g+C,
\]
which proves
\eqref{euclidean D4u pointwise estimate}.

Finally, integrating over $[0,T)$ and applying
Lemma~\ref{lemma for D4u- L2 estimate}, we obtain
\[
\begin{aligned}
\int_0^T\int_M|D^4u|^2\,dv_g\,dt
&\leq
C\int_0^T\int_M|\nabla^3Du|^2\,dv_g\,dt
+CT\\
&\leq C(1+T).
\end{aligned}
\]
This proves \eqref{euclidean D4u spacetime estimate}
and completes the proof.
\end{proof}

\begin{lemma}
\label{nabla3du comparison with fourth order term in the equation}
There exists a constant $C>0$, independent
of $T$, such that
\begin{equation}\label{nabla3du fourth order comparison}
\int_M|\nabla^3Du|^2\,dv_g
\leq
C\int_M
|\operatorname{div}^{\nabla}(\Delta Du)|^2\,dv_g+C
\end{equation}
for every $t\in[0,T)$.
\end{lemma}

\begin{proof}
We return to the estimates established in the proof of
Lemma~\ref{lemma for D4u- L2 estimate}.
Before substituting the evolution equation
\eqref{general-sesqui-flow} into the fourth-order term,
the commutator estimates and the bounds for the nonlinear
terms established there give, for every $\epsilon>0$,
\[
\begin{aligned}
\int_M|\nabla^3Du|^2\,dv_g
&\leq
C\int_M
|\operatorname{div}^{\nabla}(\Delta Du)|^2\,dv_g+
C\int_M|\nabla^2Du|^2\,dv_g\\
&\quad+\epsilon\int_M|\nabla^3Du|^2\,dv_g
+C_\epsilon.
\end{aligned}
\]
Here we have used the same estimates for the lower-order
terms as in the proof of
Lemma~\ref{lemma for D4u- L2 estimate},
without making use of the evolution equation.

Choosing $\epsilon>0$ sufficiently small and absorbing
the corresponding term into the left-hand side, we obtain
\[
\begin{aligned}
\int_M|\nabla^3Du|^2\,dv_g
&\leq
C\int_M
|\operatorname{div}^{\nabla}(\Delta Du)|^2\,dv_g+
C\int_M|\nabla^2Du|^2\,dv_g+C.
\end{aligned}
\]

Applying \eqref{interpolation nabla2Du nabla3Du},
we have, for every $\epsilon>0$,
\[
\int_M|\nabla^2Du|^2\,dv_g
\leq
\epsilon\int_M|\nabla^3Du|^2\,dv_g
+C_\epsilon.
\]
Consequently,
\[
\begin{aligned}
\int_M|\nabla^3Du|^2\,dv_g
&\leq
C\int_M
|\operatorname{div}^{\nabla}(\Delta Du)|^2\,dv_g+
C\epsilon\int_M|\nabla^3Du|^2\,dv_g
+C_\epsilon.
\end{aligned}
\]

Choosing $\epsilon>0$ sufficiently small so that
$C\epsilon<1/2$, and absorbing the corresponding
term into the left-hand side, we conclude that
\[
\int_M|\nabla^3Du|^2\,dv_g
\leq
C\int_M
|\operatorname{div}^{\nabla}(\Delta Du)|^2\,dv_g+C.
\]
This completes the proof.
\end{proof}

\begin{lemma}\label{L2-estimate for time derivative}

There exist constants $\delta>0$ and $C>0$,
independent of $s$ and $t$, such that for every
$0\leq s<t<T$ satisfying $t-s<\delta$, we have
\[
    \sup_{s\leq t'\leq t}
    \int_M|\partial_tu(t')|^2\,dv_g
    \leq
    C\int_M|\partial_tu(s)|^2\,dv_g+C.
\]
\end{lemma}

\begin{proof}

Differentiating \eqref{general-sesqui-flow}
covariantly with respect to time and testing
the resulting equation with $\partial_tu$,
we obtain
\begin{align}
\frac12\int_{M_s^t}\partial_t|\partial_tu|^2
&+
\int_{M_s^t}
\delta_2(u)
\left\langle
\nabla_{\partial_t}
\left(
\operatorname{div}^{\nabla}(\Delta Du)
\right),
\partial_tu
\right\rangle
\nonumber\\
&=
\int_{M_s^t}
\delta_1(u)
\left\langle
\nabla_{\partial_t}\Delta u,\partial_tu
\right\rangle
\nonumber\\
&\quad
-
\int_{M_s^t}
\delta_2(u)
\left\langle
\nabla_{\partial_t}
\left[
R^N
\left(
(\nabla Du)(e_i,e_j),Du(e_i)
\right)
Du(e_j)
\right],
\partial_tu
\right\rangle
\nonumber\\
&\quad
+
\int_{M_s^t}
\partial_t\delta_1(u)
\langle\Delta u,\partial_tu\rangle
\nonumber\\
&\quad
-
\int_{M_s^t}
\partial_t\delta_2(u)
\left\langle
\operatorname{div}^{\nabla}(\Delta Du)
+
R^N
\left(
(\nabla Du)(e_i,e_j),Du(e_i)
\right)
Du(e_j),
\partial_tu
\right\rangle,
\label{eq:time-derivative-first}
\end{align}
where repeated indices are summed over a
local orthonormal frame $\{e_i\}$ and $M_s^t=M\times[s,t]$.

Since $\delta_1(u)$ and $\delta_2(u)$ depend only on time and remain
bounded from above and below by positive constants in the case under
consideration, differentiating the curvature term gives

\begin{align*}
&\left|
\int_{M_s^t}
\delta_2(u)
\left\langle
\nabla_{\partial_t}
\left[
R^N
\left(
(\nabla Du)(e_i,e_j),Du(e_i)
\right)
Du(e_j)
\right],
\partial_tu
\right\rangle
\right|\\
&\qquad\leq
c\int_{M_s^t}
\Bigl(
|\partial_tu|^2|\nabla Du||Du|^2+
|\partial_tu||\nabla Du||Du|
|\nabla\partial_tu|+
|\partial_tu|
|\nabla_{\partial_t}(\nabla Du)|
|Du|^2
\Bigr)\\
&\qquad=:I_1+I_2+I_3.
\end{align*}

We next consider the principal fourth-order term.
We introduce the following curvature terms
\[
\begin{aligned}
I_4
&=
\int_{M_s^t}
\delta_2(u)
\left\langle
R^N(\partial_tu,Du(e_i))
(\Delta Du)(e_i),
\partial_tu
\right\rangle,\\
I_5
&=
\int_{M_s^t}
\delta_2(u)
\left\langle
R^N(Du(e_i),\partial_tu)
(\nabla Du)(e_i,e_j),
\nabla_{e_j}\partial_tu
\right\rangle,\\
I_6
&=
\int_{M_s^t}
\delta_2(u)
\left\langle
R^N(\partial_tu,Du(e_i))Du(e_j),
(\nabla^2\partial_tu)(e_i,e_j)
\right\rangle.
\end{aligned}
\]

Using integration by parts and the
commutation formulas for covariant
derivatives, we obtain
\begin{align}
&\int_{M_s^t}
\delta_2(u)
\left\langle
\nabla_{\partial_t}
\left(
\operatorname{div}^{\nabla}(\Delta Du)
\right),
\partial_tu
\right\rangle
\nonumber\\
&\quad=
-\int_{M_s^t}
\delta_2(u)
\left\langle
\nabla_{\partial_t}(\Delta Du),
\nabla\partial_tu
\right\rangle
+I_4
\nonumber\\
&\quad=
\int_{M_s^t}
\delta_2(u)
\left\langle
\nabla_{\partial_t}(\nabla Du),
\nabla^2\partial_tu
\right\rangle
+I_4+I_5
\nonumber\\
&\quad=
\int_{M_s^t}
\delta_2(u)
|\nabla^2\partial_tu|^2
+I_4+I_5+I_6.
\label{eq:principal-time-derivative}
\end{align}

We next consider the terms arising from
differentiating the coefficients $\delta_1(u)$
and $\delta_2(u)$. Rather than estimating
these terms separately, we combine them
using \eqref{general-sesqui-flow}.
Since
\[
\begin{aligned}
&\operatorname{div}^{\nabla}(\Delta Du)
+
R^N\left(
(\nabla Du)(e_i,e_j),Du(e_i)
\right)Du(e_j)=
\frac{\delta_1}{\delta_2}\Delta u
-
\frac{1}{\delta_2}\partial_tu,
\end{aligned}
\]
we obtain
\begin{align}
&\int_{M_s^t}
(\partial_t\delta_1)
\langle\Delta u,\partial_tu\rangle
\nonumber-
\int_{M_s^t}
(\partial_t\delta_2)
\left\langle
\operatorname{div}^{\nabla}(\Delta Du)
+
R^N\left(
(\nabla Du)(e_i,e_j),Du(e_i)
\right)Du(e_j),
\partial_tu
\right\rangle
\nonumber\\
&=
\int_{M_s^t}
\left(
\partial_t\delta_1
-
\frac{\delta_1}{\delta_2}
\partial_t\delta_2
\right)
\langle\Delta u,\partial_tu\rangle
\nonumber+
\int_{M_s^t}
\frac{\partial_t\delta_2}{\delta_2}
|\partial_tu|^2
\nonumber\\
&=
\int_{M_s^t}
\left[
2(\partial_t\delta_1)
\langle\Delta u,\partial_tu\rangle
+
\frac{\partial_t\delta_2}{\delta_2}
|\partial_tu|^2
\right],
\label{eq:combined-coefficient-terms}
\end{align}
where in the last equality we used
$\delta_1\delta_2=1$.

Furthermore, we compute the time derivatives
of the coefficients $\delta_1$ and $\delta_2$.
Recall that
\[
    \delta_1=\left(\frac{F_2}{E_0}\right)^{1/2},
    \qquad
    \delta_2=\delta_1^{-1}.
\]
Differentiating $\delta_1$ with respect to time,
we obtain
\[
\begin{aligned}
\partial_t\delta_1
&=
\frac{\delta_1}{2F_2}\frac{dF_2}{dt}
-
\frac{\delta_1}{2E_0}\frac{dE_0}{dt}.
\end{aligned}
\]
By the first variation formulas,
\[
    \frac{dE_0}{dt}
    =
    -\int_M
    \langle\Delta u,\partial_tu\rangle\,dv_g
\]
and
\[
\begin{aligned}
\frac{dF_2}{dt}
&=
\int_M
\left\langle
\operatorname{div}^{\nabla}(\Delta Du)
+
R^N\bigl(
(\nabla Du)(e_i,e_j),Du(e_i)
\bigr)Du(e_j),
\partial_tu
\right\rangle\,dv_g.
\end{aligned}
\]
Using the evolution equation
\eqref{general-sesqui-flow}, we deduce that
\[
\begin{aligned}
\frac{dF_2}{dt}
&=
\frac{\delta_1}{\delta_2}
\int_M
\langle\Delta u,\partial_tu\rangle\,dv_g-
\frac{1}{\delta_2}
\int_M|\partial_tu|^2\,dv_g.
\end{aligned}
\]
Consequently,
\[
\begin{aligned}
\partial_t\delta_1
=
\frac{\delta_1^2}{2F_2\delta_2}
\int_M
\langle\Delta u,\partial_tu\rangle\,dv_g-
\frac{\delta_1}{2F_2\delta_2}
\int_M|\partial_tu|^2\,dv_g+
\frac{\delta_1}{2E_0}
\int_M
\langle\Delta u,\partial_tu\rangle\,dv_g.
\end{aligned}
\]
Since $\delta_1\delta_2=1$ and
$\delta_1^2=F_2/E_0$, this simplifies to
\[
\partial_t\delta_1
=
\frac{\delta_1}{E_0}
\int_M
\langle\Delta u,\partial_tu\rangle\,dv_g
-
\frac{1}{2E_0}
\int_M|\partial_tu|^2\,dv_g.
\]
Finally, differentiating
$\delta_2=\delta_1^{-1}$ gives
\[
    \partial_t\delta_2
    =
    -\delta_2^2\partial_t\delta_1.
\]

The uniform bounds for $E_0$ and $F_2$,
together with the Cauchy--Schwarz inequality,
give
\[
|\partial_t\delta_1|
+
|\partial_t\delta_2|
\leq
C\left(
\|\partial_tu\|_{L^2(M)}
+
\|\partial_tu\|_{L^2(M)}^2
\right).
\]
Consequently,
\begin{align}
&\left|
\int_{M_s^t}
\left[
2(\partial_t\delta_1)
\langle\Delta u,\partial_tu\rangle
+
\frac{\partial_t\delta_2}{\delta_2}
|\partial_tu|^2
\right]
\right|
\nonumber\\
&\quad\leq
C\int_s^t
\left(
\|\partial_tu\|_{L^2(M)}^2
+
\|\partial_tu\|_{L^2(M)}^3
+
\|\partial_tu\|_{L^2(M)}^4
\right)d\tau
\nonumber\\
&\quad\leq
C\int_s^t
\left(
\|\partial_tu\|_{L^2(M)}^2
+
\|\partial_tu\|_{L^2(M)}^4
\right)d\tau.
\label{eq:combined-coefficient-estimate}
\end{align}

Combining \eqref{eq:time-derivative-first},
\eqref{eq:principal-time-derivative},
\eqref{eq:combined-coefficient-terms} and \eqref{eq:combined-coefficient-estimate},
we therefore obtain
\begin{align}
&\frac12\int_{M_s^t}
\partial_t|\partial_tu|^2
+
\int_{M_s^t}
\delta_2(u)|\nabla^2\partial_tu|^2
\nonumber\\
&\quad\leq
\int_{M_s^t}
\delta_1(u)
\langle
\nabla_{\partial_t}\Delta u,\partial_tu
\rangle
\nonumber\\
&\qquad+
I_1+I_2+I_3-I_4-I_5-I_6
\nonumber\\
&\qquad+
C\int_s^t
\left(
\|\partial_tu\|_{L^2(M)}^2
+
\|\partial_tu\|_{L^2(M)}^4
\right)d\tau.
\label{eq:time-derivative-combined}
\end{align}

We first estimate $I_1$. By H\"older's inequality and the Sobolev embedding \eqref{L6 du}, we obtain
\begin{align}
I_1
&\leq
c\int_s^t\int_M
|\partial_tu|^2|\nabla Du||Du|^2
\nonumber\\
&\leq
c\int_s^t
\left(\int_M|\partial_tu|^6\right)^{1/3}
\left(\int_M|\nabla Du|^3\right)^{1/3}
\left(\int_M|Du|^6\right)^{1/3}
\,d\tau
\nonumber\\
&\leq
c\int_s^t
\|\partial_tu\|_{L^6(M)}^2
\|\nabla Du\|_{L^3(M)}
\,d\tau.
\label{eq:I1-first}
\end{align}
By \eqref{G-N ineq for compact manifolds}
and Kato's inequality,
\begin{equation}
\|\partial_tu\|_{L^6(M)}^2
\leq
c\|\partial_tu\|_{L^2(M)}
\|\nabla^2\partial_tu\|_{L^2(M)}
+
c\|\partial_tu\|_{L^2(M)}^2,
\label{eq:GN-ut}
\end{equation}
while
\begin{equation}
\|\nabla Du\|_{L^3(M)}
\leq
c\|\nabla Du\|_{L^2(M)}^{1/2}
\|\nabla^2Du\|_{L^2(M)}^{1/2}
+
c\|\nabla Du\|_{L^2(M)}.
\label{eq:GN-nabla-Du}
\end{equation}
Since $F_2(u)$ is uniformly bounded,
$\|\nabla Du\|_{L^2(M)}\leq c$, and hence
\begin{equation}
\|\nabla Du\|_{L^3(M)}
\leq
c\left(
1+\|\nabla^2Du\|_{L^2(M)}^{1/2}
\right).
\label{eq:nabla-Du-L3}
\end{equation}
Substituting \eqref{eq:GN-ut} and \eqref{eq:nabla-Du-L3} into
\eqref{eq:I1-first}, we obtain
\begin{align}
I_1
&\leq
c\int_s^t
\Big(
\|\partial_tu\|_{L^2(M)}
\|\nabla^2\partial_tu\|_{L^2(M)}
+
\|\partial_tu\|_{L^2(M)}^2
\Big)
\nonumber\\
&\hspace{3cm}\times
\left(
1+\|\nabla^2Du\|_{L^2(M)}^{1/2}
\right)
\,d\tau.
\end{align}
Using Young's inequality, for every $\varepsilon>0$,
\begin{align}
I_1
&\leq
\varepsilon
\int_{M_s^t}|\nabla^2\partial_tu|^2
\nonumber+
c_\varepsilon
\int_s^t
\left(\int_M|\partial_tu|^2\right)
\left[
1+
\left(\int_M|\nabla^2Du|^2\right)^{1/2}
\right]
\,d\tau.
\label{eq:I1-young}
\end{align}
Therefore,
\begin{align}
I_1
&\leq
\varepsilon
\int_{M_s^t}|\nabla^2\partial_tu|^2
\nonumber+
c_\varepsilon
\sup_{s\leq t'\leq t}
\int_M|\partial_tu(t')|^2
\left[
(t-s)
+
\int_s^t
\left(\int_M|\nabla^2Du|^2\right)^{1/2}
\,d\tau
\right].
\end{align}
By Cauchy--Schwarz in time,
\begin{equation}
\int_s^t
\left(\int_M|\nabla^2Du|^2\right)^{1/2}
\,d\tau
\leq
(t-s)^{1/2}
\left(
\int_s^t\int_M|\nabla^2Du|^2
\right)^{1/2}.
\end{equation}
Using lemma~\ref{lemma for D3u-L2 estimate},
\[
\int_0^T\int_M|\nabla^2Du|^2\leq c(1+T),
\]
we conclude that
\begin{align}
I_1
&\leq
\varepsilon
\int_{M_s^t}|\nabla^2\partial_tu|^2
\nonumber+
c_\varepsilon
\left((t-s)+(t-s)^{1/2}\right)
\sup_{s\leq t'\leq t}
\int_M|\partial_tu(t')|^2.
\end{align}

Consequently, for every fixed $\varepsilon>0$,
we may choose $\delta>0$ sufficiently small
such that, whenever $t-s<\delta$,
\begin{equation}
I_1
\leq
\varepsilon
\int_{M_s^t}|\nabla^2\partial_tu|^2
+
\varepsilon
\sup_{s\leq t'\leq t}
\int_M|\partial_tu(t')|^2\,dv_g.
\label{eq:I1-estimate}
\end{equation}

We next estimate $I_2$. By H\"older's inequality and the Sobolev
inequality, we obtain

\begin{align}
I_2
&\leq
c\int_s^t\int_M
|\partial_tu||\nabla\partial_tu||Du||\nabla Du|
\nonumber\\
&\leq
c\int_s^t
\left(\int_M|\nabla\partial_tu|^2\right)^{1/2}
\left(\int_M|\partial_tu|^6\right)^{1/6}
\left(\int_M|\nabla Du|^6\right)^{1/6}
\left(\int_M|Du|^6\right)^{1/6}
\,d\tau
\nonumber\\
&\leq
c\int_s^t
\left(\int_M|\nabla\partial_tu|^2\right)^{1/2}
\left(\int_M|\partial_tu|^6\right)^{1/6}
\left(\int_M|\nabla Du|^6\right)^{1/6}
\,d\tau
\nonumber\\
&\leq
c\int_s^t
\left(\int_M|\nabla\partial_tu|^2\right)^{1/2}
\left(
\int_M
\left(
|\nabla\partial_tu|^2+|\partial_tu|^2
\right)
\right)^{1/2}
\nonumber\\
&\hspace{3cm}\times
\left(
\int_M
\left(
|\nabla^2Du|^2+|\nabla Du|^2
\right)
\right)^{1/2}
\,d\tau.
\label{eq:I2-holder-time}
\end{align}

By integration by parts and H\"older's inequality, we have
\begin{align}
\int_M |\nabla\partial_tu|^2
\leq
c\int_M
|\partial_tu|\,|\nabla^2\partial_tu|
\nonumber\leq
c\left(\int_M|\partial_tu|^2\right)^{1/2}
\left(\int_M|\nabla^2\partial_tu|^2\right)^{1/2}.
\label{eq:interpolation-time-derivative}
\end{align}

Returning to \eqref{eq:I2-holder-time}, the Sobolev
inequality, the uniform bound for $F_2(u)$,
and \eqref{eq:interpolation-time-derivative}
give
\begin{align}
I_2
&\leq
c\int_s^t
\left(
\int_M|\partial_tu|^2
\right)^{1/2}
\left(
\int_M|\nabla^2\partial_tu|^2
\right)^{1/2}
\left(
1+\left(\int_M|\nabla^2Du|^2\right)^{1/2}
\right)d\tau
\nonumber\\
&\quad+
c\int_s^t
\left(\int_M|\partial_tu|^2\right)
\left(
1+\left(\int_M|\nabla^2Du|^2\right)^{1/2}
\right)d\tau.
\end{align}

By Cauchy--Schwarz in time, we obtain
\begin{align}
I_2
&\leq
c\left(
\sup_{s\leq t'\leq t}
\int_M|\partial_tu(t')|^2\,dv_g
\right)^{1/2}
\left(
\int_{M_s^t}|\nabla^2\partial_tu|^2
\right)^{1/2}
\nonumber\\
&\quad\times
\left[
(t-s)^{1/2}
+
\left(
\int_{M_s^t}|\nabla^2Du|^2
\right)^{1/2}
\right]
\nonumber\\
&\quad+
c\sup_{s\leq t'\leq t}
\int_M|\partial_tu(t')|^2\,dv_g
\nonumber\\
&\quad\times
\left[
(t-s)
+
(t-s)^{1/2}
\left(
\int_{M_s^t}|\nabla^2Du|^2
\right)^{1/2}
\right].
\label{eq:I2-time-holder}
\end{align}

By Lemma~\ref{lemma for D3u-L2 estimate},
\[
\int_0^T\int_M|\nabla^2Du|^2\,dv_g\,d\tau
\leq c(1+T).
\]
Hence, by the absolute continuity of the
Lebesgue integral, for every $\eta>0$ there
exists $\delta>0$ such that
\[
\int_{M_s^t}|\nabla^2Du|^2<\eta
\]
whenever $0\leq s<t<T$ and $t-s<\delta$.

It follows from \eqref{eq:I2-time-holder}
that
\begin{align}
I_2
&\leq
c(\delta^{1/2}+\eta^{1/2})
\left(
\sup_{s\leq t'\leq t}
\int_M|\partial_tu(t')|^2\,dv_g
\right)^{1/2}
\left(
\int_{M_s^t}|\nabla^2\partial_tu|^2
\right)^{1/2}
\nonumber\\
&\quad+
c(\delta+\delta^{1/2}\eta^{1/2})
\sup_{s\leq t'\leq t}
\int_M|\partial_tu(t')|^2\,dv_g.
\end{align}

Applying Young's inequality, we obtain
\begin{align}
I_2
&\leq
\varepsilon
\int_{M_s^t}|\nabla^2\partial_tu|^2
\nonumber\\
&\quad+
\left[
\frac{c}{\varepsilon}
(\delta^{1/2}+\eta^{1/2})^2
+
c(\delta+\delta^{1/2}\eta^{1/2})
\right]
\sup_{s\leq t'\leq t}
\int_M|\partial_tu(t')|^2\,dv_g.
\end{align}

For every $\varepsilon>0$, we first choose
$\eta>0$ sufficiently small and then
$\delta>0$ sufficiently small, subject
to the absolute continuity condition,
so that the coefficient in square brackets
is at most $\varepsilon$. Consequently,
\begin{equation}
I_2
\leq
\varepsilon
\int_{M_s^t}|\nabla^2\partial_tu|^2
+
\varepsilon
\sup_{s\leq t'\leq t}
\int_M|\partial_tu(t')|^2\,dv_g.
\label{eq:I2-estimate}
\end{equation}

For $I_3$, using Young's inequality,
H\"older's inequality, the Sobolev inequality,
and the uniform bound for $\|Du\|_{L^6(M)}$,
we obtain

\begin{align}
I_3
&\leq\varepsilon\int_{M_s^t}|\nabla_{\partial_t}(\nabla Du)|^2
+c_\varepsilon\int_{M_s^t}|\partial_tu|^2|Du|^4
\nonumber\\
&\leq\varepsilon\int_{M_s^t}|\nabla_{\partial_t}(\nabla Du)|^2
+c_\varepsilon\int_s^t
\left(\int_M|\partial_tu|^6\,dv_g\right)^{1/3}
\left(\int_M|Du|^6\,dv_g\right)^{2/3}\,d\tau
\nonumber\\
&\leq\varepsilon\int_{M_s^t}|\nabla_{\partial_t}(\nabla Du)|^2
+c_\varepsilon\int_{M_s^t}
\left(|\nabla\partial_tu|^2+|\partial_tu|^2\right).
\label{eq:I3-first}
\end{align}

Furthermore, commuting the covariant time
and spatial derivatives gives
\[
\begin{aligned}
&\nabla_{\partial_t}
\bigl((\nabla Du)(e_i,e_j)\bigr)=
(\nabla^2\partial_tu)(e_i,e_j)
+
R^N(\partial_tu,Du(e_i))Du(e_j).
\end{aligned}
\]
Consequently, since $N$ is compact,
\begin{align}
&\int_{M_s^t}
|\nabla_{\partial_t}(\nabla Du)|^2
\nonumber\\
&\quad\leq
2\int_{M_s^t}
|\nabla^2\partial_tu|^2
+
c\int_{M_s^t}
|\partial_tu|^2|Du|^4
\nonumber\\
&\quad\leq
2\int_{M_s^t}
|\nabla^2\partial_tu|^2
+
c\int_{M_s^t}
\left(
|\nabla\partial_tu|^2+
|\partial_tu|^2
\right),
\label{eq:I3-commutation}
\end{align}
where the last inequality follows from
H\"older's inequality, the Sobolev inequality,
and the uniform bound for $\|Du\|_{L^6(M)}$.

By
\eqref{eq:interpolation-time-derivative},
\[
\begin{aligned}
\int_M|\nabla\partial_tu|^2\,dv_g
&\leq
c\left(
\int_M|\partial_tu|^2\,dv_g
\right)^{1/2}
\left(
\int_M|\nabla^2\partial_tu|^2\,dv_g
\right)^{1/2}\\
&\leq
\eta\int_M|\nabla^2\partial_tu|^2\,dv_g
+
c_\eta\int_M|\partial_tu|^2\,dv_g
\end{aligned}
\]
for every $\eta>0$.

Substituting this into
\eqref{eq:I3-commutation}, and choosing
$\eta>0$ sufficiently small, we obtain
\[
\begin{aligned}
\int_{M_s^t}
|\nabla_{\partial_t}(\nabla Du)|^2
&\leq
c\int_{M_s^t}
|\nabla^2\partial_tu|^2+
c\int_{M_s^t}|\partial_tu|^2.
\end{aligned}
\]

Returning to \eqref{eq:I3-first}
and applying
\eqref{eq:interpolation-time-derivative}
once more, we conclude that
\[
\begin{aligned}
I_3
&\leq
c\varepsilon
\int_{M_s^t}
|\nabla^2\partial_tu|^2+
c_\varepsilon
\int_{M_s^t}|\partial_tu|^2.
\end{aligned}
\]
Here the coefficient of the highest-order
term can be made arbitrarily small
by choosing $\varepsilon>0$ appropriately.

Finally,
\[
\int_{M_s^t}|\partial_tu|^2
\leq
(t-s)
\sup_{s\leq t'\leq t}
\int_M|\partial_tu(t')|^2\,dv_g.
\]
Therefore, for every $\varepsilon>0$,
choosing $\delta>0$ sufficiently small
and assuming $t-s<\delta$, we obtain
\begin{equation}
I_3
\leq
\varepsilon
\int_{M_s^t}|\nabla^2\partial_tu|^2
+
\varepsilon
\sup_{s\leq t'\leq t}
\int_M|\partial_tu(t')|^2\,dv_g.
\label{eq:I3-estimate}
\end{equation}

We next estimate $I_4$. By H\"older's inequality, the Sobolev
inequality, and the uniform bound for $\|Du\|_{L^6(M)}$, we obtain
\begin{align}
I_4
&\leq
c\int_s^t
\left(\int_M|\partial_tu|^6\right)^{1/3}
\left(\int_M|Du|^6\right)^{1/6}
\left(\int_M|\Delta Du|^2\right)^{1/2}
\,d\tau
\nonumber\\
&\leq
c\int_s^t
\left(
\int_M
\left(
|\nabla\partial_tu|^2+|\partial_tu|^2
\right)
\right)
\left(\int_M|\Delta Du|^2\right)^{1/2}
\,d\tau.
\label{eq:I4-first}
\end{align}
By integration by parts,
\begin{align}
\int_M|\Delta Du|^2
&=
-\int_M
\left\langle
\nabla Du,\nabla\Delta Du
\right\rangle
\nonumber\\
&\leq
c\left(\int_M|\nabla Du|^2\right)^{1/2}
\left(\int_M|\nabla^3Du|^2\right)^{1/2}.
\label{eq:I4-interpolation}
\end{align}
Consequently,
\begin{align}
I_4
&\leq
c\int_s^t
\left(
\int_M
\left(
|\nabla\partial_tu|^2+|\partial_tu|^2
\right)
\right)
\left[
\left(\int_M|\nabla Du|^2\right)^{1/2}
\left(\int_M|\nabla^3Du|^2\right)^{1/2}
\right]^{1/2}
\,d\tau
\nonumber\\
&\leq
c\int_s^t
\left(
\int_M
\left(
|\nabla\partial_tu|^2+|\partial_tu|^2
\right)
\right)
\left(\int_M|\nabla^3Du|^2\right)^{1/4}
\,d\tau.
\label{eq:I4-final}
\end{align}
Using integration by parts once more, we have
\begin{equation}
\int_M|\nabla\partial_tu|^2
\leq
c\left(\int_M|\partial_tu|^2\right)^{1/2}
\left(\int_M|\nabla^2\partial_tu|^2\right)^{1/2}.
\end{equation}
Hence by using lemma~\ref{lemma for D4u- L2 estimate} we obtain
\begin{align}
I_4
&\leq
c\int_s^t
\left(\int_M|\partial_tu|^2\right)^{1/2}
\left(\int_M|\nabla^2\partial_tu|^2\right)^{1/2}
\left(\int_M|\nabla^3Du|^2\right)^{1/4}
\,d\tau
\nonumber\\
&\quad+
c\int_s^t
\left(\int_M|\partial_tu|^2\right)
\left(\int_M|\nabla^3Du|^2\right)^{1/4}
\,d\tau
\nonumber\\
&\leq
c\delta^{1/4}
\left(
\sup_{s\leq t'\leq t}
\int_M|\partial_tu(t')|^2
\right)^{1/2}
\left(
\int_{M_s^t}|\nabla^2\partial_tu|^2
\right)^{1/2}
\left(
\int_{M_s^t}|\nabla^3Du|^2
\right)^{1/4}
\nonumber\\
&\quad+
c\delta^{3/4}
\left(
\sup_{s\leq t'\leq t}
\int_M|\partial_tu(t')|^2
\right)
\left(
\int_{M_s^t}|\nabla^3Du|^2
\right)^{1/4}
\nonumber\\
&\leq
c\delta^{1/4}
\left(
\sup_{s\leq t'\leq t}
\int_M|\partial_tu(t')|^2
\right)^{1/2}
\left(
\int_{M_s^t}|\nabla^2\partial_tu|^2
\right)^{1/2}
\nonumber\\
&\quad+
c\delta^{3/4}
\sup_{s\leq t'\leq t}
\int_M|\partial_tu(t')|^2
\nonumber\\
&\leq
c\left(\delta^{1/4}+\delta^{3/4}\right)
\sup_{s\leq t'\leq t}
\int_M|\partial_tu(t')|^2
+
c\delta^{1/4}
\int_{M_s^t}|\nabla^2\partial_tu|^2.
\label{eq:I4-final-b}
\end{align}

Therefore,
for every $\varepsilon>0$ we may choose
$\delta>0$ sufficiently small such that,
whenever $t-s<\delta$,
\begin{equation}
|I_4|
\leq
\varepsilon\int_{M_s^t}
|\nabla^2\partial_tu|^2
+
\varepsilon
\sup_{s\leq t'\leq t}
\int_M|\partial_tu(t')|^2\,dv_g.
\label{eq:I4-estimate}
\end{equation}

The term $I_5$ has the same structure as $I_2$.
Indeed,
\[
|I_5|
\leq
c\int_{M_s^t}
|\partial_tu|\,|\nabla\partial_tu|\,
|Du|\,|\nabla Du|.
\]
Therefore, arguing exactly as in the estimate
of $I_2$, we obtain, for every $\varepsilon>0$
and sufficiently small $t-s<\delta$,
\begin{equation}
|I_5|
\leq
\varepsilon
\int_{M_s^t}|\nabla^2\partial_tu|^2
+
\varepsilon
\sup_{s\leq t'\leq t}
\int_M|\partial_tu(t')|^2\,dv_g.
\label{eq:I5-estimate}
\end{equation}

Finally, by Young's inequality, H\"older's
inequality, the Sobolev inequality, and the
uniform bound for $\|Du\|_{L^6(M)}$,
we have

\begin{align}
|I_6|
&\leq\varepsilon\int_{M_s^t}|\nabla^2\partial_tu|^2
+c_\varepsilon\int_{M_s^t}|\partial_tu|^2|Du|^4
\nonumber\\
&\leq\varepsilon\int_{M_s^t}|\nabla^2\partial_tu|^2
+c_\varepsilon\int_s^t
\left(\int_M|\partial_tu|^6\,dv_g\right)^{1/3}
\left(\int_M|Du|^6\,dv_g\right)^{2/3}\,d\tau
\nonumber\\
&\leq\varepsilon\int_{M_s^t}|\nabla^2\partial_tu|^2
+c_\varepsilon\int_{M_s^t}
\left(|\nabla\partial_tu|^2+|\partial_tu|^2\right).
\label{eq:I6-first}
\end{align}

By integration by parts
and Young's inequality, for every $\eta>0$,
\[
\begin{aligned}
\int_M|\nabla\partial_tu|^2\,dv_g
&=
-\int_M
\langle\Delta\partial_tu,\partial_tu\rangle\,dv_g\\
&\leq
c\left(\int_M|\partial_tu|^2\,dv_g\right)^{1/2}
\left(\int_M|\nabla^2\partial_tu|^2\,dv_g\right)^{1/2}\\
&\leq
\eta\int_M|\nabla^2\partial_tu|^2\,dv_g
+
c_\eta\int_M|\partial_tu|^2\,dv_g.
\end{aligned}
\]
Substituting this into \eqref{eq:I6-first}
and choosing $\eta>0$ sufficiently small,
we obtain, after adjusting $\varepsilon$,
\[
\begin{aligned}
|I_6|
&\leq
\varepsilon
\int_{M_s^t}|\nabla^2\partial_tu|^2
+
c_\varepsilon
\int_{M_s^t}|\partial_tu|^2.
\end{aligned}
\]
Since
\[
\int_{M_s^t}|\partial_tu|^2
\leq
(t-s)
\sup_{s\leq t'\leq t}
\int_M|\partial_tu(t')|^2\,dv_g,
\]
we conclude that, for sufficiently small
$t-s<\delta$,
\begin{equation}
|I_6|
\leq
\varepsilon
\int_{M_s^t}|\nabla^2\partial_tu|^2
+
\varepsilon
\sup_{s\leq t'\leq t}
\int_M|\partial_tu(t')|^2\,dv_g.
\label{eq:I6-estimate}
\end{equation}

It remains to estimate the contribution from
the time derivatives of the coefficients.
By \eqref{eq:combined-coefficient-estimate},
\begin{align}
&\left|
\int_{M_s^t}
\left[
2(\partial_t\delta_1)
\langle\Delta u,\partial_tu\rangle
+
\frac{\partial_t\delta_2}{\delta_2}
|\partial_tu|^2
\right]
\right|
\nonumber\\
&\quad\leq
C\int_{M_s^t}|\partial_tu|^2
+
C\int_s^t
\left(
\int_M|\partial_tu|^2
\right)^2d\tau
\nonumber\\
&\quad\leq
C\left[
(t-s)
+
\int_{M_s^t}|\partial_tu|^2
\right]
\sup_{s\leq t'\leq t}
\int_M|\partial_tu(t')|^2\,dv_g.
\label{eq:combined-coefficient-sup}
\end{align}

By lemma~\ref{energy decreasing for sesqui-harmonic map},
\[
\int_0^T\int_M|\partial_tu|^2\,dv_g\,d\tau
\leq C.
\]
Hence the function
\[
\tau\longmapsto
\int_M|\partial_tu(\tau)|^2\,dv_g
\]
belongs to $L^1(0,T)$. By the absolute
continuity of its integral, for every
$\varepsilon>0$ we may choose $\delta>0$
sufficiently small such that
\[
C\left[
(t-s)+
\int_{M_s^t}|\partial_tu|^2
\right]
\leq\varepsilon
\]
whenever $0\leq s<t<T$ and $t-s<\delta$.
Consequently,
\begin{equation}
\begin{aligned}
&\left|
\int_{M_s^t}
\left[
2(\partial_t\delta_1)
\langle\Delta u,\partial_tu\rangle
+
\frac{\partial_t\delta_2}{\delta_2}
|\partial_tu|^2
\right]
\right|\leq
\varepsilon
\sup_{s\leq t'\leq t}
\int_M|\partial_tu(t')|^2\,dv_g.
\end{aligned}
\label{eq:combined-coefficient-final}
\end{equation}

Combining \eqref{eq:time-derivative-combined},
the estimates for $I_1,\ldots,I_6$,
and \eqref{eq:combined-coefficient-final},
and using the positive lower bound for
$\delta_2(u)$, we obtain, for sufficiently
small $\varepsilon>0$ and $t-s<\delta$,
\[
\begin{aligned}
&\sup_{s\leq t'\leq t}
\int_M|\partial_tu(t')|^2\,dv_g
+
c\int_{M_s^t}
|\nabla^2\partial_tu|^2\\
&\qquad\leq
c\int_M|\partial_tu(s)|^2\,dv_g
+
\varepsilon
\sup_{s\leq t'\leq t}
\int_M|\partial_tu(t')|^2\,dv_g
+
c.
\end{aligned}
\]
Choosing $\varepsilon>0$ sufficiently small
and absorbing the corresponding term
into the left-hand side, we conclude that
\[
\sup_{s\leq t'\leq t}
\int_M|\partial_tu(t')|^2\,dv_g
\leq
c\int_M|\partial_tu(s)|^2\,dv_g+c.
\]
This completes the proof.

\end{proof}

\begin{lemma}
\label{uniform L2 estimate for fourth order flow term}

There exist constants $\delta>0$ and $C>0$,
independent of $t$ and $t'$, such that
for every $t\in[\delta/2,T)$ and
$t'\in[t-\delta/4,t]$, we have
\begin{equation}
    \int_M
    \left|
    \operatorname{div}^{\nabla}(\Delta Du)(\cdot,t')
    \right|^2\,dv_g
    \leq C.
\end{equation}
\end{lemma}

\begin{proof}
Rearranging \eqref{general-sesqui-flow} and using
$\delta_1\delta_2=1$, we obtain
\[
\begin{aligned}
\operatorname{div}^{\nabla}(\Delta Du)
&=
-\delta_1(u)\partial_tu
+\delta_1(u)^2\Delta u-
R^N\left(
(\nabla Du)(e_i,e_j),Du(e_i)
\right)Du(e_j).
\end{aligned}
\]
Since $E_0$ and $F_2$ are uniformly bounded above
and below by positive constants, the coefficients
$\delta_1(u)$ and $\delta_2(u)$ are uniformly bounded.
Consequently,
\begin{align}
&\int_M
\left|
\operatorname{div}^{\nabla}(\Delta Du)
\right|^2\,dv_g
\nonumber\\
&\qquad\leq
C\int_M|\partial_tu|^2\,dv_g
+C\int_M|\Delta u|^2\,dv_g
+C\int_M|Du|^4|\nabla Du|^2\,dv_g.
\end{align}

By the uniform bound for $F_2(u(t))$
and the trace inequality,
\[
\int_M|\Delta u|^2\,dv_g
\leq C\int_M|\nabla Du|^2\,dv_g
\leq C.
\]
Moreover, by H\"older's inequality,
the Sobolev inequality,
and Kato's inequality, we obtain
\begin{align}
\int_M|Du|^4|\nabla Du|^2\,dv_g
&\leq
\left(\int_M|Du|^6\,dv_g\right)^{2/3}
\left(\int_M|\nabla Du|^6\,dv_g\right)^{1/3}
\nonumber\\
&\leq
C\int_M|\nabla^2Du|^2\,dv_g+C,
\end{align}
where we have used the uniform bounds for
$\|Du\|_{L^2(M)}$ and
$\|\nabla Du\|_{L^2(M)}$.

By \eqref{interpolation nabla2Du nabla3Du},
for every $\epsilon>0$,
\[
\int_M|\nabla^2Du|^2\,dv_g
\leq
\epsilon\int_M|\nabla^3Du|^2\,dv_g
+C_\epsilon.
\]
Applying
Lemma~\ref{nabla3du comparison with fourth order term in the equation},
we obtain
\begin{align}
\int_M|Du|^4|\nabla Du|^2\,dv_g
&\leq
C\epsilon\int_M
\left|
\operatorname{div}^{\nabla}(\Delta Du)
\right|^2\,dv_g
+C_\epsilon.
\end{align}
Combining the preceding estimates gives
\begin{align}
&\int_M
\left|
\operatorname{div}^{\nabla}(\Delta Du)
\right|^2\,dv_g
\nonumber\\
&\qquad\leq
C\int_M|\partial_tu|^2\,dv_g
+C\epsilon\int_M
\left|
\operatorname{div}^{\nabla}(\Delta Du)
\right|^2\,dv_g
+C_\epsilon.
\end{align}
Choosing $\epsilon>0$ sufficiently small
and absorbing the corresponding term into
the left-hand side yields
\begin{equation}
\label{fourth order flow term controlled by ut}
\int_M
\left|
\operatorname{div}^{\nabla}(\Delta Du)
\right|^2\,dv_g
\leq
C\int_M|\partial_tu|^2\,dv_g+C.
\end{equation}

Now fix $t\in[\delta/2,T)$, where $\delta>0$
is chosen as in
Lemma~\ref{L2-estimate for time derivative}.
For every $s\in[t-\delta/2,t-\delta/4]$,
we have
\[
\sup_{t-\delta/4\leq t'\leq t}
\int_M|\partial_tu(t')|^2\,dv_g
\leq
C\int_M|\partial_tu(s)|^2\,dv_g+C.
\]
Taking the infimum over
$s\in[t-\delta/2,t-\delta/4]$ and applying
Lemma~\ref{energy decreasing for sesqui-harmonic map},
we obtain
\begin{align}
\sup_{t-\delta/4\leq t'\leq t}
\int_M|\partial_tu(t')|^2\,dv_g
&\leq
C\inf_{t-\delta/2\leq s\leq t-\delta/4}
\int_M|\partial_tu(s)|^2\,dv_g+C
\nonumber\\
&\leq
\frac{4C}{\delta}
\int_{t-\delta/2}^{t-\delta/4}
\int_M|\partial_tu|^2\,dv_g\,ds+C
\nonumber\leq C.
\end{align}

Finally, applying
\eqref{fourth order flow term controlled by ut},
we conclude that
\[
\sup_{t-\delta/4\leq t'\leq t}
\int_M
\left|
\operatorname{div}^{\nabla}(\Delta Du)(\cdot,t')
\right|^2\,dv_g
\leq C.
\]
This completes the proof.
\end{proof}

\begin{lemma}
\label{uniform L2 estimate for D4u}

There exist constants $\delta>0$ and $C>0$,
independent of $t$, such that
\begin{equation}\label{uniform D4u L2 estimate}
    \sup_{\delta/2\leq t<T}
    \int_M|D^4u(\cdot,t)|^2\,dv_g
    \leq C.
\end{equation}
\end{lemma}

\begin{proof}
By
Lemma~\ref{nabla3du comparison with fourth order term in the equation},
we have
\[
\int_M|\nabla^3Du|^2\,dv_g
\leq
C\int_M
\left|
\operatorname{div}^{\nabla}(\Delta Du)
\right|^2\,dv_g+C.
\]
Applying
Lemma~\ref{uniform L2 estimate for fourth order flow term},
we obtain
\begin{equation}
\label{uniform nabla3Du L2 estimate}
\int_M|\nabla^3Du(\cdot,t')|^2\,dv_g
\leq C
\end{equation}
for every $t\in[\delta/2,T)$ and
$t'\in[t-\delta/4,t]$.

On the other hand, by
Lemma~\ref{lemma for euclidean D4u- L2 estimate},
\[
\int_M|D^4u|^2\,dv_g
\leq
C\int_M|\nabla^3Du|^2\,dv_g+C.
\]
Combining this inequality with
\eqref{uniform nabla3Du L2 estimate},
we conclude that
\[
\int_M|D^4u(\cdot,t')|^2\,dv_g\leq C
\]
for every $t\in[\delta/2,T)$ and
$t'\in[t-\delta/4,t]$.
This gives \eqref{uniform D4u L2 estimate} and completes the proof.
\end{proof}

\begin{thm}
\label{higher regularity of sesquiharmonic map flow}

There exists $\delta>0$ such that, for every
$t\in[\delta/2,T)$, the parabolic H\"older norms
of $u$ and all its derivatives are uniformly bounded
on $M\times[t-\delta/4,t]$.
The bounds may depend on the fixed solution $u$,
the order of differentiation, and $\delta$,
but are independent of $t$.

Moreover, if $T<\infty$, then $u(t)$ converges in $C^\infty(M)$
to a smooth map $u_T:M\to N$ as $t\to T$,
and the solution extends smoothly beyond $T$.
Consequently, if $T<\infty$ is the maximal
existence time of a smooth solution, then
$E_0(u(t))$ and $F_2(u(t))$ cannot both remain
bounded above and below by positive constants
as $t\to T$.
\end{thm}

\begin{proof}
By Lemma~\ref{uniform L2 estimate for D4u},
applied with a smaller time if necessary,
the maps $u(\cdot,t')$ are uniformly bounded
in $W^{4,2}(M,\mathbb R^k)$ for all
$t'\in[\delta/8,T)$, where $N$ is identified
with its image under a fixed isometric embedding
into $\mathbb R^k$.

Since $\dim M=3$, the Sobolev embedding theorem
implies that $Du(\cdot,t')$ and
$D^2u(\cdot,t')$ are uniformly bounded
in $L^\infty(M)$. Moreover, $D^3u(\cdot,t')$
is uniformly bounded in $L^6(M)$.

We now express \eqref{general-sesqui-flow}
as a fourth-order parabolic system in the
ambient Euclidean space. Let $\pi_N$ denote
the nearest-point projection onto $N$.
Using $u=\pi_N\circ u$ and the identities
relating intrinsic and ambient covariant
derivatives, as in
\cite{harandi2026sesquiharmonic},
we obtain
\begin{equation}\label{case1-extrinsic-equation}
\begin{aligned}
&\partial_tu+\delta_2(u)D^4u(e_l,e_i,e_i,e_l)\\
&\quad=\delta_1(u)
\bigl(\Delta^Eu-d^2\pi_N(u)(Du,Du)\bigr)\\
&+\delta_2(u)A_1(u)(Du,D^3u)
+\delta_2(u)A_2(u)(D^2u,D^2u)\\
&+\delta_2(u)A_3(u)(Du,Du,D^2u)
+\delta_2(u)A_4(u)(Du,Du,Du,Du).
\end{aligned}
\end{equation}
Here $D$ denotes the ambient covariant
derivative, and $A_1,\ldots,A_4$ are smooth
tensor-valued functions of $u$, uniformly
bounded since $N$ is compact.

Since $\delta_1(u(t))$ and $\delta_2(u(t))$
are spatially constant and uniformly bounded
above and below by positive constants,
the equation is uniformly fourth-order
parabolic.

In order to normalise the principal coefficient,
we introduce the time reparametrisation
\[
    t=\phi(s),\qquad v(x,s)=u(x,\phi(s)),
\]
where
\[
    \phi'(s)=\delta_1(u(\phi(s))).
\]
Since $\delta_1\delta_2=1$, the coefficient
of the fourth-order term in the rescaled
equation becomes one. Furthermore, the
original and rescaled time intervals have
comparable lengths.

We now follow the regularity argument of
Lamm~\cite{lamm2004biharmonic}, see also
\cite{harandi2026sesquiharmonic}.
By the estimates established above, the
right-hand side of the rescaled equation
is uniformly bounded in $L^6$ on time
intervals of fixed length.

Applying the fourth-order parabolic $L^6$
estimates with a suitable time cut-off,
see \cite[Theorem~1.23(i)]{amann2016cauchy},
and returning to the original time variable,
we obtain
\[
    \|\partial_tu\|_{L^6(M\times I)}
    +\|u\|_{L^6(I;W^{4,6}(M))}
    \leq C
\]
on smaller time intervals $I$.

By the Sobolev embedding
$W^{1,6}(M)\hookrightarrow L^\infty(M)$,
we have
\[
\begin{aligned}
\int_I\|D^3u\|_{L^\infty(M)}^6\,dt'
&\leq C\int_I
\left(
    \|D^4u\|_{L^6(M)}^6
    +\|D^3u\|_{L^6(M)}^6
\right)\,dt'\\
&\leq C.
\end{aligned}
\]
Combining this estimate with the uniform
$L^6(M)$ bound for $D^3u$, we obtain
\[
\begin{aligned}
\int_I\int_M|D^3u|^{12}\,dv_g\,dt'
&\leq
\sup_{t'\in I}\|D^3u(t')\|_{L^6(M)}^6
\int_I\|D^3u(t')\|_{L^\infty(M)}^6\,dt'\\
&\leq C.
\end{aligned}
\]

Consequently, the right-hand side of the
rescaled equation is uniformly bounded in
$L^{12}$. Applying the fourth-order parabolic
$L^{12}$ estimates once more, we obtain
\[
u\in
W^{1,12}(I';L^{12}(M,\mathbb R^k))
\cap
L^{12}(I';W^{4,12}(M,\mathbb R^k))
\]
with uniform bounds on smaller time intervals
$I'\subset I$.

Since $12>\dim M+4=7$, the parabolic
Sobolev embedding theorem yields uniform
$C^{\alpha,\alpha/4}$ bounds for the spatial
derivatives up to order three, for every
$\alpha\in(0,5/12)$.
In particular, $E_0(u(\cdot))$ and
$F_2(u(\cdot))$ are uniformly H\"older
continuous in time. Since both energies
are bounded away from zero, the same holds
for $\delta_1$ and $\delta_2$.

The desired uniform parabolic H\"older
bounds for $u$ and all its derivatives
now follow by successive applications of
the interior parabolic Schauder estimates,
see \cite[Theorem~1.23(ii)]{amann2016cauchy},
with a slightly smaller H\"older exponent,
and a standard bootstrap argument, after
choosing the intermediate time intervals
slightly larger than $[t-\delta/4,t]$.

Moreover, the uniform bounds for all spatial
derivatives, together with the evolution
equation and the bounds for $\delta_1$
and $\delta_2$, imply that
\[
    \sup_{\delta/2\leq t<T}
    \|\partial_tu(t)\|_{C^k(M)}\leq C_k
\]
for every $k\geq0$.
Consequently, for $\delta/2\leq s<t<T$,
\[
    \|u(t)-u(s)\|_{C^k(M)}
    \leq C_k(t-s).
\]
If $T<\infty$, the maps $u(t)$ are
therefore Cauchy in every $C^k(M)$ norm
as $t\to T$. Hence
\[
    u(t)\to u_T
    \qquad\text{in }C^\infty(M)
\]
for some smooth map $u_T:M\to N$.

Since $E_0(u_T)$ and $F_2(u_T)$
remain strictly positive, the equation
is nondegenerate at $u_T$.
Invoking the local existence and uniqueness
theory for the nondegenerate equation,
as discussed in
Section~\ref{Preliminaries and Derivation of the Flow Equation},
we may restart the flow at $u_T$.
The resulting solution provides a smooth
continuation beyond $T$.
\end{proof}

\section{Degenerate Regimes}\label{Degenrate Regime}

Throughout this section, we investigate the behaviour of the flow when one of the two energies approaches zero, causing the coefficients of the evolution equation to degenerate.

\begin{lemma}
\label{case2-energy-bound}
Let
$u\in C^\infty(M\times[0,T),N)$
be a solution of \eqref{general-sesqui-flow},
where $T<\infty$. Then
\begin{equation}\label{case2-E0-bound}
    E_0(u(t))
    \leq
    Ct^{1/3}F_{\mathrm{ses}}(u(0))+C,
    \qquad 0\leq t<T.
\end{equation}
In particular, $E_0(u(t))$ remains uniformly
bounded on $[0,T)$.
\end{lemma}

\begin{proof}
By integration by parts, we have
\[
\begin{aligned}
\frac{d}{dt}
\left(
\int_M |Du|^2\,dv_g
\right)^{3/2}
&=
-3
\left(
\int_M |Du|^2\,dv_g
\right)^{1/2}
\int_M
\langle\partial_tu,\Delta u\rangle\,dv_g\\
&\leq
3
\|Du\|_{L^2(M)}
\|\partial_tu\|_{L^2(M)}
\|\Delta u\|_{L^2(M)}.
\end{aligned}
\]

Since $\dim M=3$, lemma~\ref{lemma:trace_estimates} gives
\[
    \|\Delta u\|_{L^2(M)}
    \leq
    \sqrt{3}\|\nabla Du\|_{L^2(M)}.
\]
Consequently,
\[
\begin{aligned}
\frac{d}{dt}
\left(
\int_M |Du|^2\,dv_g
\right)^{3/2}
&\leq
C\|Du\|_{L^2(M)}
\|\nabla Du\|_{L^2(M)}
\|\partial_tu\|_{L^2(M)}\\
&=
CF_{\mathrm{ses}}(u(t))
\|\partial_tu\|_{L^2(M)}\leq
CF_{\mathrm{ses}}(u(0))
\|\partial_tu\|_{L^2(M)},
\end{aligned}
\]
where we have used the monotonicity of
$F_{\mathrm{ses}}$ from
Lemma~\ref{energy decreasing for sesqui-harmonic map}.

Integrating over $[0,t]$, we obtain
\[
\begin{aligned}
\left(
\int_M |Du(t)|^2\,dv_g
\right)^{3/2}
&\leq
CF_{\mathrm{ses}}(u(0))
\int_0^t
\|\partial_su\|_{L^2(M)}\,ds+
\left(
\int_M |Du(0)|^2\,dv_g
\right)^{3/2}.
\end{aligned}
\]

By the Cauchy--Schwarz inequality in time,
\[
\begin{aligned}
\left(
\int_M |Du(t)|^2\,dv_g
\right)^{3/2}
&\leq
CF_{\mathrm{ses}}(u(0))
\left(
t\int_0^t\int_M
|\partial_su|^2\,dv_g\,ds
\right)^{1/2}\\
&\quad+\left(
\int_M |Du(0)|^2\,dv_g
\right)^{3/2}.
\end{aligned}
\]

Using again
Lemma~\ref{energy decreasing for sesqui-harmonic map},
we have
\[
    \int_0^t\int_M
    |\partial_su|^2\,dv_g\,ds
    \leq
    C F_{\mathrm{ses}}(u(0)).
\]
It follows that
\[
\begin{aligned}
\left(
\int_M |Du(t)|^2\,dv_g
\right)^{3/2}
&\leq
C\sqrt{t}\,
F_{\mathrm{ses}}(u(0))^{3/2}
+C.
\end{aligned}
\]

Taking the power $2/3$ and adjusting
the constants, we conclude that
\[
    E_0(u(t))
    \leq
    Ct^{1/3}F_{\mathrm{ses}}(u(0))+C.
\]
Since $T<\infty$, this gives a uniform
bound for $E_0(u(t))$ on $[0,T)$,
which completes the proof.
\end{proof}

We next establish a topological obstruction to the simultaneous vanishing of the first- and second-order energies. In particular, in the regime where the second-order energy tends to zero, the first-order energy remains bounded away from zero. This observation will be used in the analysis of possible singularities of the flow.

\begin{prop}
\label{prop:H3-lower-bound}
Suppose that $u_0:M\to N$ is a smooth map
which is not null-homotopic, and let
$u\in C^\infty(M\times[0,T),N)$ be a
solution of \eqref{general-sesqui-flow}
with $u(\cdot,0)=u_0$ and $T<\infty$.

If
\[
    \liminf_{t\to T}F_2(u(t))=0,
\]
then
\[
    \lim_{t\to T}F_2(u(t))=0
    \qquad\text{and}\qquad
    \liminf_{t\to T}E_0(u(t))>0.
\]
\end{prop}

\begin{proof}
Since $T<\infty$, by
Lemma~\ref{case2-energy-bound}, there exists
a constant $C>0$ such that
\[
    E_0(u(t))\leq C
\]
for every $t\in[0,T)$.

By Lemma~\ref{energy decreasing for sesqui-harmonic map},
\[
    \int_0^T\int_M|\partial_tu|^2\,dv_g\,dt
    \leq C.
\]
After identifying $N$ with its image under
a fixed isometric embedding into
$\mathbb R^k$, the Cauchy--Schwarz inequality
gives
\[
\begin{aligned}
\|u(t)-u(s)\|_{L^2(M)}
\leq (t-s)^{1/2}
\left(
    \int_s^t\int_M|\partial_\tau u|^2
    \,dv_g\,d\tau
\right)^{1/2}.
\end{aligned}
\]
Since $T<\infty$, it follows that $u(t)$
is Cauchy in $L^2(M)$ as $t\to T$.
Hence there exists $u_T\in L^2(M,\mathbb R^k)$
such that
\[
    u(t)\to u_T
    \qquad\text{strongly in }L^2(M).
\]

Now suppose that
\[
    \liminf_{t\to T}F_2(u(t))=0.
\]
Then there exists a sequence $t_j\to T$
such that
\[
    F_2(u(t_j))\to0.
\]
By the Sobolev inequality and Kato's
inequality,
\[
\begin{aligned}
\|Du(t_j)\|_{L^6(M)}
&\leq C\left(
    \|\nabla Du(t_j)\|_{L^2(M)}
    +\|Du(t_j)\|_{L^2(M)}
\right)\\
&\leq C\left(
    F_2(u(t_j))^{1/2}
    +E_0(u(t_j))^{1/2}
\right)\leq C.
\end{aligned}
\]
By Sobolev embedding, the maps
$u(t_j)$ are uniformly H\"older continuous.
Since $N$ is compact, the Arzel\`a--Ascoli
theorem implies that, after passing to
a subsequence,
\[
    u(t_j)\to u_T
    \qquad\text{uniformly on }M,
\]
where the limit agrees with the
$L^2$-limit obtained above. In particular,
$u_T$ has a continuous representative
with values in $N$.

We claim that $u_T$ is not constant.
Indeed, suppose that $u_T\equiv p$ for
some $p\in N$. Choose
$0<r<\operatorname{inj}(N)$, where $\operatorname{inj}(N)$ is the injectivity radius of $N$.
By the uniform convergence, for all
sufficiently large $j$,
\[
    u(t_j)(M)\subset B_r^N(p),
\]
where $B_r^N(p)$ denotes the geodesic ball
in $N$ centred at $p$, and $B_r(0)$ denotes
the ball of radius $r$ in $T_pN$.
Since $\exp_p$ is a diffeomorphism
from $B_r(0)$ onto $B_r^N(p)$, the map
\[
    H_j(x,s)=
    \exp_p\left(
    (1-s)\exp_p^{-1}(u(x,t_j))
    \right)
\]
defines a homotopy between $u(t_j)$
and the constant map $p$.
Thus $u(t_j)$ is null-homotopic.
Since $u(t_j)$ is homotopic to $u_0$
through the smooth flow, this contradicts
the assumption that $u_0$ is not
null-homotopic. Hence $u_T$ is nonconstant.
 Since $M$ is
connected, we have
\[
    \|u_T-\overline{u_T}\|_{L^2(M)}>0,
\]
where the bar denotes the 
average over $M$.

Since $u(t)\to u_T$ strongly in $L^2(M)$,
we obtain
\[
\begin{aligned}
\|u(t)-\overline{u(t)}\|_{L^2(M)}
\longrightarrow
\|u_T-\overline{u_T}\|_{L^2(M)}>0.
\end{aligned}
\]
By Poincar\'e's inequality,
\[
\begin{aligned}
\|u(t)-\overline{u(t)}\|_{L^2(M)}^2
&\leq C\|Du(t)\|_{L^2(M)}^2\\
&=2CE_0(u(t)).
\end{aligned}
\]
Consequently,
\[
    \liminf_{t\to T}E_0(u(t))>0.
\]

Finally, since $E_0(u(t))$ is uniformly
bounded and $F_2(u(t_j))\to0$, we have
\[
    F_{\mathrm{ses}}(u(t_j))^2
    =E_0(u(t_j))F_2(u(t_j))\to0.
\]
Since $F_{\mathrm{ses}}$ is nonnegative
and nonincreasing, it follows that
\begin{equation}\label{eq:case2-energy-product-limit}
    \lim_{t\to T}
    E_0(u(t))F_2(u(t))=0.
\end{equation}
Combining this with the positive lower
bound for $E_0(u(t))$, we conclude that
\[
    F_2(u(t))
    =\frac{E_0(u(t))F_2(u(t))}
           {E_0(u(t))}
    \longrightarrow0
\]
as $t\to T$, which completes the proof.
\end{proof}

We next investigate more precisely how the maps approach
the class of totally geodesic maps and whether
singularities can occur at the limiting time.
The argument is due to Moser~\cite{moser2010regularity},
which in turn goes back to the classical blow-up
argument of Schoen~\cite{schoen1984analytic}.

Since in the present case
\[
    \lim_{t\to T}F_2(u(t))=0,
\]
and $E_0(u(t))$ remains bounded above and,
by Proposition~\ref{prop:H3-lower-bound},
bounded away from zero, we have
\[
    \lim_{t\to T}\delta_1(u(t))
    =
    \lim_{t\to T}
    \sqrt{\frac{F_2(u(t))}{E_0(u(t))}}
    =0,
\]
and consequently,
\[
    \lim_{t\to T}\delta_2(u(t))
    =
    \lim_{t\to T}\frac{1}{\delta_1(u(t))}
    =\infty.
\]

It is therefore convenient to reparametrise time
so that the coefficient of the fourth-order term
becomes one. Let
\[
    t=\phi(s),\qquad
    v(x,s)=u(x,\phi(s)),
\]
where
\[
    \phi'(s)=\delta_1(u(\phi(s))).
\]
Since $\delta_1\delta_2=1$, multiplying
\eqref{general-sesqui-flow} by $\phi'(s)$
gives
\begin{equation}\label{case2-rescaled-time-equation}
\begin{aligned}
    \partial_s v
    =
    \delta_1(v)^2\Delta v
    -
    \operatorname{div}^{\nabla}(\Delta Dv)-
    R^N\left(
        (\nabla Dv)(e_i,e_j),Dv(e_i)
    \right)Dv(e_j).
\end{aligned}
\end{equation}
Thus the fourth-order term has a fixed
coefficient, while
\[
    \lim_{t\to T}\delta_1(u(t))^2=0.
\]

We shall prove the following theorem.

\begin{thm}\label{case2-small-energy-regularity}
Let $u\in C^\infty(M\times[0,T),N)$,
where $T<\infty$, be a solution of
\eqref{general-sesqui-flow} with initial
data $u_0$ which is not null-homotopic.
Assume furthermore that
\[
    \liminf_{t\to T}F_2(u(t))=0.
\]

Let $v(x,s)=u(x,\phi(s))$ be the time
reparametrised solution defined above,
satisfying \eqref{case2-rescaled-time-equation}
on $M\times[0,S)$, where $S\leq\infty$.
Then there exist constants
$\epsilon_0>0$, $R_0>0$, $C>0$, and
$s_*\in[0,S)$ such that the following holds.

Let $0<R\leq R_0$, $z_0=(x_0,s_0)$,
and suppose that
\[
    P_R(z_0)
    =
    B_R(x_0)\times(s_0-R^4,s_0]
    \subset M\times(s_*,S).
\]
If
\begin{equation}\label{case2-small-L3}
    \sup_{s_0-R^4<s\leq s_0}
    \int_{B_R(x_0)}
    |Dv(x,s)|^3\,dv_g
    <\epsilon_0,
\end{equation}
then
\[
    \sup_{P_{R/2}(z_0)}
    |\nabla^2Dv|
    \leq \frac{C}{R^3}.
\]
Here $\epsilon_0$, $R_0$, and $C$
depend only on the fixed geometric data
and the bounds obtained from the initial
data and Proposition~\ref{prop:H3-lower-bound},
but are independent of $R$, $x_0$,
$s_0$, and the blow-up scale.
\end{thm}

\begin{proof}
By rescaling the metric and the time variable,
we may assume that $R=1$. On a general Riemannian
manifold, this rescaling is understood with respect
to the rescaled domain metric.
We write
\[
    P_r=B_r(0)\times(-r^4,0].
\]
For $0\leq r<1$, define
\[
    g(r)=\sup_{P_r}|\nabla^2Dv|^{1/3}.
\]
Choose $\rho\in[0,1)$ such that
\begin{equation}\label{case2-rho-choice}
    (1-\rho)g(\rho)
    =
    \max_{0\leq r\leq1}(1-r)g(r),
\end{equation}
and choose $z_1=(x_1,s_1)\in \overline{P_\rho}$
such that
\[
    |\nabla^2Dv(z_1)|^{1/3}=g(\rho).
\]

If
\[
    (1-\rho)g(\rho)\leq4,
\]
then \eqref{case2-rho-choice} gives
\[
    \frac12g\left(\frac12\right)
    \leq(1-\rho)g(\rho)\leq4.
\]
Thus
\[
    g\left(\frac12\right)\leq8,
\]
and consequently
\[
    \sup_{P_{1/2}}|\nabla^2Dv|\leq8^3.
\]

It therefore remains to exclude the alternative
\begin{equation}\label{case2-large-case}
    (1-\rho)g(\rho)>4.
\end{equation}

Set $\lambda=g(\rho)$.
Using geodesic normal coordinates centred at
$x_1$, define
\begin{equation}\label{case2-blowup-rescaling}
    w(y,\tau)
    =
    v\left(
        \exp_{x_1}\left(\frac{y}{\lambda}\right),
        s_1+\frac{\tau}{\lambda^4}
      \right).
\end{equation}
Let
\[
    \Phi_\lambda(y)
    =
    \exp_{x_1}\left(\frac{y}{\lambda}\right)
\]
and equip the rescaled domain with the metric
\[
    \widetilde g_\lambda
    =
    \lambda^2\Phi_\lambda^*g.
\]
All covariant derivatives and norms of $w$
below are taken with respect to
$\widetilde g_\lambda$ and the pullback
connection on $w^*TN$.

Under this rescaling,
\[
\begin{aligned}
    |Dw|_{\widetilde g_\lambda}
    &=\lambda^{-1}|Dv|_g,\\
    |\nabla Dw|_{\widetilde g_\lambda}
    &=\lambda^{-2}|\nabla Dv|_g,\\
    |\nabla^2Dw|_{\widetilde g_\lambda}
    &=\lambda^{-3}|\nabla^2Dv|_g.
\end{aligned}
\]
In particular,
\begin{equation}\label{case2-normalization}
    |\nabla^2Dw(0,0)|=1.
\end{equation}

If \eqref{case2-large-case} holds, then
\[
    \frac1{\lambda}
    <
    \frac{1-\rho}{4}
    <
    \frac{1-\rho}{2}.
\]
Thus the cylinder $P_1$ in the rescaled
variables corresponds to a cylinder contained
in
\[
    P_{\rho+\frac1{\lambda}}
    \subset P_{\frac{1+\rho}{2}}.
\]
Moreover, by \eqref{case2-rho-choice},
\[
    \frac{1-\rho}{2}
    g\left(\frac{1+\rho}{2}\right)
    \leq(1-\rho)g(\rho),
\]
so that
\[
    g\left(\frac{1+\rho}{2}\right)
    \leq2g(\rho).
\]
It follows that
\begin{equation}\label{case2-third-order-bound}
    \sup_{P_1}|\nabla^2Dw|\leq8.
\end{equation}

The $L^3$-norm of the first derivative
is invariant under this rescaling.
Indeed, for every $\tau\in(-1,0]$,
setting
\[
    s=s_1+\frac{\tau}{\lambda^4},
\]
we obtain
\[
\begin{aligned}
&\int_{B_1}
|Dw(y,\tau)|^3\,dv_{\widetilde g_\lambda}=
\int_{B_{1/\lambda}(x_1)}
|Dv(x,s)|^3\,dv_g
\leq\epsilon_0.
\end{aligned}
\]
Hence
\begin{equation}\label{case2-rescaled-smallness}
    \sup_{-1<\tau\leq0}
    \int_{B_1}|Dw(y,\tau)|^3
    \,dv_{\widetilde g_\lambda}
    \leq\epsilon_0.
\end{equation}

Under the rescaling
\eqref{case2-blowup-rescaling},
the equation satisfied by $w$ becomes
\begin{equation}\label{case2-rescaled-intrinsic-equation}
\begin{aligned}
    \partial_\tau w
    &=
    a(\tau)\Delta w
    -
    \operatorname{div}^{\nabla}(\Delta Dw)-
    R^N\left(
        (\nabla Dw)(e_i,e_j),Dw(e_i)
    \right)Dw(e_j),
\end{aligned}
\end{equation}
where
\[
    a(\tau)
    =
    \frac1{\lambda^2}
    \delta_1\left(
        v\left(s_1+\frac{\tau}{\lambda^4}\right)
    \right)^2.
\]

By Proposition~\ref{prop:H3-lower-bound},
the assumptions of the theorem imply
\[
    \lim_{t\to T}F_2(u(t))=0,
    \qquad
    \liminf_{t\to T}E_0(u(t))>0.
\]
Consequently,
\[
    \delta_1(u(t))^2
    =
    \frac{F_2(u(t))}{E_0(u(t))}
    \longrightarrow0.
\]
By the time reparametrisation, the same
conclusion holds for $\delta_1(v(s))^2$
as $s\to S$.

We may therefore choose $s_*<S$ such that
\[
    \delta_1(v(s))^2\leq1
    \qquad\text{for all }s\in[s_*,S).
\]
Since the cylinder under consideration lies
in $M\times(s_*,S)$, and since $\lambda>4$, we have
\[
\begin{aligned}
0\leq a(\tau)
&=
\lambda^{-2}
\delta_1\left(
v\left(s_1+\frac{\tau}{\lambda^4}\right)
\right)^2\leq\lambda^{-2}
\leq\frac1{16}
\end{aligned}
\]
for every $\tau\in(-1,0]$. In particular, the coefficient $a(\tau)$
is uniformly bounded, independently of
the blow-up scale and the rescaled time.

We regard $w$ as an $\mathbb R^\ell$-valued
map using the isometric embedding
$N\hookrightarrow\mathbb R^\ell$.
Let $\pi_N$ denote the nearest point
projection onto $N$.

Since $N$ is compact, the identities relating ambient and intrinsic
covariant derivatives, as in
\cite{harandi2026sesquiharmonic}, give

\begin{equation}\label{case2-D3-estimate}
    |D^3w|
    \leq
    |\nabla^2Dw|
    +C|\nabla Dw||Dw|
    +C|Dw|^3.
\end{equation}
Similarly, the fourth-order identities give
\begin{equation}\label{case2-fourth-intrinsic-extrinsic}
    |\nabla^3Dw|
    \leq
    C\left(
        |D^4w|
        +|Dw||D^3w|
        +|D^2w|^2
        +|Dw|^2|D^2w|
        +|Dw|^4
    \right).
\end{equation}

Following the approach of Moser~\cite{moser2005blowup}, we can express
\eqref{case2-rescaled-intrinsic-equation}
as a fourth-order parabolic system in the
ambient Euclidean space. More precisely,
let $D$ denote the ambient
covariant derivative. Using $w=\pi_N\circ w$
and the corresponding identities for the
covariant derivatives, we obtain

\begin{equation}\label{case2-extrinsic-equation}
\begin{aligned}
\partial_\tau w+D^4w(e_l,e_i,e_i,e_l)
={}&a(\tau)\bigl(\Delta^Ew-d^2\pi_N(w)(Dw,Dw)\bigr)\\
&+A_1(w)(Dw,D^3w)+A_2(w)(D^2w,D^2w)\\
&+A_3(w)(Dw,Dw,D^2w)+A_4(w)(Dw,Dw,Dw,Dw).
\end{aligned}
\end{equation}

The tensors $A_1,\ldots,A_4$ depend
smoothly on $w$ and are uniformly bounded
since $N$ is compact. The principal fourth-order operator
now has coefficient one, while
$a(\tau)$ is uniformly bounded
as established above.
Consequently, the equation is
uniformly fourth-order parabolic,
and the second-order term can be
treated as a lower-order perturbation.

By the Gagliardo--Nirenberg interpolation
inequality in local coordinates~\cite[Theorem~1]{nirenberg1966extended},
\eqref{case2-third-order-bound},
\eqref{case2-D3-estimate}, and
\eqref{case2-rescaled-smallness}, we obtain
uniform bounds for the lower-order
ambient derivatives on smaller cylinders.

More precisely, applying the interpolation
inequality to $Dw$ on nested geodesic balls,
we obtain
\begin{align}
\|Dw\|_{L^\infty}
&\leq
C\|D^3w\|_{L^\infty}^{1/3}
\|Dw\|_{L^3}^{2/3}
+C\|Dw\|_{L^3},
\label{case2-interpolation-Dw}\\
\|D^2w\|_{L^\infty}
&\leq
C\|D^3w\|_{L^\infty}^{2/3}
\|Dw\|_{L^3}^{1/3}
+C\|Dw\|_{L^3}.
\label{case2-interpolation-D2w}
\end{align}

Since
\[
    |\nabla Dw|
    \leq|D^2w|+C|Dw|^2,
\]
equations \eqref{case2-D3-estimate} and
\eqref{case2-third-order-bound} imply
\begin{equation}\label{case2-D3-absorption}
\begin{aligned}
\|D^3w\|_{L^\infty}
&\leq
C+C\|D^2w\|_{L^\infty}\|Dw\|_{L^\infty}\\
&\quad+C\|Dw\|_{L^\infty}^3.
\end{aligned}
\end{equation}
By \eqref{case2-rescaled-smallness},
\[
    \|Dw\|_{L^3}\leq\epsilon_0^{1/3}.
\]
Substituting \eqref{case2-interpolation-Dw}
and \eqref{case2-interpolation-D2w} into
\eqref{case2-D3-absorption}, we obtain
\[
\begin{aligned}
\|D^3w\|_{L^\infty}
&\leq
C
+C\epsilon_0^{1/3}\|D^3w\|_{L^\infty}+
C\epsilon_0^{2/3}\|D^3w\|_{L^\infty}
+C\epsilon_0^{1/3}.
\end{aligned}
\]
Thus, choosing $\epsilon_0>0$
sufficiently small, we obtain
\[
    \|D^3w\|_{L^\infty}\leq C.
\]
It follows from
\eqref{case2-interpolation-Dw} and
\eqref{case2-interpolation-D2w} that
\[
    \|Dw\|_{L^\infty}
    +\|D^2w\|_{L^\infty}
    +\|D^3w\|_{L^\infty}
    \leq C
\]
on a smaller cylinder.

Since the coefficient $a(\tau)$ is uniformly
bounded, we may apply the local fourth-order
parabolic $L^p$ estimates to
\eqref{case2-extrinsic-equation}.
 Thus, on a smaller cylinder,
we obtain

\begin{equation}\label{case2-W41p-bound}
    \|\partial_\tau w\|_{L^p(P_{3/4})}
    +
    \sum_{j=0}^{4}
    \|D^j w\|_{L^p(P_{3/4})}
    \leq C_p.
\end{equation}

for every finite $p>1$, where $C_p$
is independent of the blow-up scale.
Choosing $p$ sufficiently large,
parabolic Sobolev embedding yields,
for some $\alpha\in(0,1)$,
\begin{equation}\label{case2-C3alpha-bound}
\begin{aligned}
\|D^3w\|_{C^{\alpha,\alpha/4}(P_{2/3})}
+\|D^2w\|_{C^{\alpha,\alpha/4}(P_{2/3})}+
\|Dw\|_{C^{\alpha,\alpha/4}(P_{2/3})}
\leq C.
\end{aligned}
\end{equation}
Together with
\eqref{case2-D3-estimate},
this gives
\begin{equation}\label{case2-holder-intrinsic}
    \|\nabla^2Dw\|_{C^{\alpha,\alpha/4}(P_{2/3})}
    \leq C.
\end{equation}
Furthermore,
\eqref{case2-fourth-intrinsic-extrinsic}
and \eqref{case2-W41p-bound} give
\begin{equation}\label{case2-intrinsic-higher-bound}
    \|\nabla^3Dw\|_{L^p(P_{2/3})}
    \leq C_p.
\end{equation}

By \eqref{case2-normalization} and
\eqref{case2-holder-intrinsic},
there exists $r_0>0$, independent of $w$,
such that
\[
    |\nabla^2Dw(y,\tau)|\geq\frac12
    \qquad\text{for }(y,\tau)\in P_{2r_0}.
\]
We choose $r_0$ sufficiently small that
$P_{3r_0}\subset P_{2/3}$.

Fix $\tau\in(-r_0^4,0]$.
Choose $\eta\in C_c^\infty(B_{2r_0})$
such that
\[
    0\leq\eta\leq1,\qquad
    \eta\equiv1\quad\text{on }B_{r_0},
\]
and
\[
    |D\eta|\leq\frac{C}{r_0},
    \qquad
    |\nabla^2\eta|\leq\frac{C}{r_0^2}.
\]

Using integration by parts
on the rescaled domain, we obtain

\[
\begin{aligned}
\int_M\eta^2|\nabla^2Dw|^2\,dv_{\widetilde g_\lambda}
&=-\int_M\left\langle\nabla Dw,
\operatorname{div}_1^\nabla(\eta^2\nabla^2Dw)
\right\rangle\,dv_{\widetilde g_\lambda}\\
&=-\int_M\left\langle\nabla Dw,
\nabla(\eta^2)\cdot\nabla^2Dw
\right\rangle\,dv_{\widetilde g_\lambda}\\
&\quad-\int_M\eta^2
\langle\nabla Dw,\Delta\nabla Dw\rangle
\,dv_{\widetilde g_\lambda}.
\end{aligned}
\]

Integrating the first term by parts
once more, we obtain

\begin{align}
\int_M\eta^2|\nabla^2Dw|^2\,dv_{\widetilde g_\lambda}
&=\int_M\left\langle Dw,\nabla^2(\eta^2)\cdot\nabla^2Dw
\right\rangle\,dv_{\widetilde g_\lambda}
\nonumber\\
&\quad+\int_M\left\langle Dw,\nabla(\eta^2)\cdot\nabla^3Dw
\right\rangle\,dv_{\widetilde g_\lambda}
\nonumber\\
&\quad-\int_M\eta^2\langle\nabla Dw,\Delta\nabla Dw\rangle
\,dv_{\widetilde g_\lambda}
\nonumber\\
&\leq\frac{C}{r_0^2}\int_{B_{2r_0}}|Dw||\nabla^2Dw|
\,dv_{\widetilde g_\lambda}
+\frac{C}{r_0}\int_{B_{2r_0}}|Dw||\nabla^3Dw|
\,dv_{\widetilde g_\lambda}
\nonumber\\
&\quad+C\left(\int_{B_{2r_0}}|\nabla Dw|^2
\,dv_{\widetilde g_\lambda}\right)^{1/2}
\left(\int_{B_{2r_0}}|\nabla^3Dw|^2
\,dv_{\widetilde g_\lambda}\right)^{1/2}.
\label{case2-first-integration}
\end{align}

By H\"older's inequality,

\begin{align}
\int_M\eta^2|\nabla^2Dw|^2\,dv_{\widetilde g_\lambda}
&\leq\frac{C}{r_0^2}
\|Dw\|_{L^3(B_{2r_0})}
\|\nabla^2Dw\|_{L^{3/2}(B_{2r_0})}
\nonumber\\
&\quad+\frac{C}{r_0}
\|Dw\|_{L^3(B_{2r_0})}
\|\nabla^3Dw\|_{L^{3/2}(B_{2r_0})}
\nonumber\\
&\quad+C\|\nabla Dw\|_{L^2(B_{2r_0})}
\|\nabla^3Dw\|_{L^2(B_{2r_0})}.
\label{case2-first-holder}
\end{align}

To estimate the remaining lower-order
term, choose
$\xi\in C_c^\infty(B_{3r_0})$
such that
\[
    \xi\equiv1\quad\text{on }B_{2r_0},
    \qquad
    0\leq\xi\leq1,
    \qquad
    |D\xi|\leq\frac{C}{r_0}.
\]
By integration by parts,

\[
\begin{aligned}
\int_M\xi^2|\nabla Dw|^2\,dv_{\widetilde g_\lambda}
&=-\int_M\left\langle Dw,
\operatorname{div}_1^\nabla(\xi^2\nabla Dw)
\right\rangle\,dv_{\widetilde g_\lambda}\\
&\leq\frac{C}{r_0}\int_{B_{3r_0}}|Dw||\nabla Dw|
\,dv_{\widetilde g_\lambda}
+C\int_{B_{3r_0}}|Dw||\nabla^2Dw|
\,dv_{\widetilde g_\lambda}.
\end{aligned}
\]

Therefore, by H\"older's inequality,

\begin{equation}\label{case2-second-holder}
\begin{aligned}
\int_{B_{2r_0}}|\nabla Dw|^2\,dv_{\widetilde g_\lambda}
&\leq\frac{C}{r_0}\|Dw\|_{L^3(B_{3r_0})}
\|\nabla Dw\|_{L^{3/2}(B_{3r_0})}\\
&\quad+C\|Dw\|_{L^3(B_{3r_0})}
\|\nabla^2Dw\|_{L^{3/2}(B_{3r_0})}.
\end{aligned}
\end{equation}

By \eqref{case2-rescaled-smallness},
\[
    \|Dw(\cdot,\tau)\|_{L^3(B_{3r_0})}
    \leq\epsilon_0^{1/3}.
\]
Moreover, the uniform bounds obtained
above for the lower order derivatives
imply that
\[
    \|\nabla Dw\|_{L^{3/2}(B_{3r_0})}
    +
    \|\nabla^2Dw\|_{L^{3/2}(B_{3r_0})}
    \leq C.
\]
Hence \eqref{case2-second-holder}
gives
\[
    \int_{B_{2r_0}}|\nabla Dw|^2
    \,dv_{\widetilde g_\lambda}
    \leq C\epsilon_0^{1/3}
\]
for every $\tau\in(-r_0^4,0]$.

We now integrate \eqref{case2-first-holder}
over $\tau\in(-r_0^4,0]$.
Using \eqref{case2-rescaled-smallness},
\eqref{case2-third-order-bound},
and the spacetime estimate
\eqref{case2-intrinsic-higher-bound},
we obtain
\begin{equation}\label{case2-final-smallness}
\int_{-r_0^4}^0
\int_{B_{r_0}}|\nabla^2Dw|^2
\,dv_{\widetilde g_\lambda}\,d\tau
\leq
C\epsilon_0^{1/3}
+
C\epsilon_0^{1/6}.
\end{equation}

On the other hand, by the choice of $r_0$,
\[
    |\nabla^2Dw|\geq\frac12
    \qquad\text{on }P_{r_0}.
\]
Consequently,
\[
\begin{aligned}
\int_{-r_0^4}^0
\int_{B_{r_0}}|\nabla^2Dw|^2
\,dv_{\widetilde g_\lambda}\,d\tau\geq
\frac14r_0^4
\operatorname{Vol}_{\widetilde g_\lambda}
(B_{r_0})\geq c_0>0,
\end{aligned}
\]
where the last inequality follows
from the uniform geometric bounds
for the rescaled metrics.

We now choose $\epsilon_0>0$
sufficiently small so that all
the smallness conditions required
throughout the proof are satisfied
and, in addition,
\[
    C\epsilon_0^{1/3}
    +C\epsilon_0^{1/6}<c_0.
\]
This contradicts
\eqref{case2-final-smallness}.
Thus \eqref{case2-large-case}
is impossible.

Consequently,
\[
    \sup_{P_{1/2}}|\nabla^2Dv|\leq C.
\]
Scaling back gives
\[
    \sup_{P_{R/2}(z_0)}|\nabla^2Dv|
    \leq\frac{C}{R^3}.
\]
This completes the proof.
\end{proof}

We now establish a result that rules out concentration of the critical $L^3$-energy of $Du$ in the degenerating regime. This, together with  theorem~\ref{case2-small-energy-regularity}, yields uniform $C^2$ convergence of the flow to a smooth totally geodesic map as $t\to T$.

\begin{thm}
\label{case2-no-concentration}
Let $u\in C^\infty(M\times[0,T),N)$,
where $T<\infty$, be a solution of
\eqref{general-sesqui-flow} with initial
data $u_0$ which is not null-homotopic.
Assume furthermore that
\[
    \liminf_{t\to T}F_2(u(t))=0.
\]

Then the critical $L^3$-energy does not
concentrate at $T$. More precisely,
\[
    \lim_{R\to0}
    \limsup_{t\to T}
    \sup_{x_0\in M}
    \int_{B_R(x_0)}
    |Du(x,t)|^3\,dv_g=0.
\]

Moreover, there exists a smooth totally
geodesic map $u_T:M\to N$ such that
\[
    u(t)\longrightarrow u_T
    \qquad\text{in }C^2(M)
    \quad\text{as }t\to T.
\]
In particular,
\[
    \nabla Du_T=0.
\]
\end{thm}

\begin{proof}

We first establish the absence of concentration
of the critical $L^3$-energy.
By Lemma~\ref{case2-energy-bound} and
Proposition~\ref{prop:H3-lower-bound},
we have
\[
    \sup_{0\leq t<T}E_0(u(t))<\infty,
    \qquad
    F_2(u(t))\to0.
\]
By the Sobolev embedding theorem on $M$
and Kato's inequality,
\[
\begin{aligned}
\|Du(t)\|_{L^6(M)}
&\leq C\left(
\|\nabla Du(t)\|_{L^2(M)}
+\|Du(t)\|_{L^2(M)}
\right)\\
&\leq C.
\end{aligned}
\]
Consequently, by H\"older's inequality,
for every sufficiently small $R>0$,

\begin{equation}\label{case2-local-L3-bound}
\begin{aligned}
\int_{B_R(x_0)}|Du(t)|^3\,dv_g
&\leq \operatorname{Vol}(B_R(x_0))^{1/2}
\|Du(t)\|_{L^6(M)}^3\\
&\leq CR^{3/2}.
\end{aligned}
\end{equation}

uniformly in $x_0\in M$ and $t\in[0,T)$.
It follows that
\[
    \lim_{R\to0}\limsup_{t\to T}
    \sup_{x_0\in M}
    \int_{B_R(x_0)}|Du(t)|^3\,dv_g=0.
\]

We next establish uniform spatial regularity.
Let $v$ be the time-reparametrised solution
introduced above, defined on $[0,S)$.
Since $F_2(u(t))\to0$, estimate
\eqref{case2-local-L3-bound} shows that
for sufficiently small fixed $R>0$,
there exists $s_1<S$ such that
\[
    \sup_{\substack{x_0\in M\\s_1\leq s<S}}
    \int_{B_R(x_0)}
    |Dv(x,s)|^3\,dv_g
    <\epsilon_0.
\]
We choose $R$ sufficiently small that
$R\leq R_0$ and that the corresponding
parabolic cylinders are contained
in the interval on which the hypotheses of
Theorem~\ref{case2-small-energy-regularity}
hold.

Applying that theorem at every
$(x_0,s_0)$ with $s_0$ sufficiently close
to $S$, we obtain
\[
    \sup_{s_2<s<S}
    \|\nabla^2Dv(s)\|_{L^\infty(M)}
    \leq C
\]
for some $s_2<S$.
Returning to the original time variable,
we conclude that
\begin{equation}\label{case2-uniform-third-derivative}
    \sup_{t_2<t<T}
    \|\nabla^2Du(t)\|_{L^\infty(M)}
    \leq C
\end{equation}
for some $t_2<T$.

On the other hand,
\[
    \|\nabla Du(t)\|_{L^2(M)}^2
    =2F_2(u(t))\to0.
\]

By Kato's inequality,
\[
    |D|\nabla Du(t)||\leq|\nabla^2Du(t)|.
\]

Applying the Gagliardo--Nirenberg inequality
\cite[Theorem~1]{nirenberg1966extended} to $|\nabla Du(t)|$
in a finite collection of coordinate balls covering $M$
and using Kato's inequality, we obtain

\[
\begin{aligned}
\|\nabla Du(t)\|_{L^\infty(M)}
&\leq C\|\nabla^2Du(t)\|_{L^\infty(M)}^{3/5}
\|\nabla Du(t)\|_{L^2(M)}^{2/5}
+C\|\nabla Du(t)\|_{L^2(M)}\\
&\leq CF_2(u(t))^{1/5}+CF_2(u(t))^{1/2}.
\end{aligned}
\]

where we used
\eqref{case2-uniform-third-derivative}
and the identity
\[
    \|\nabla Du(t)\|_{L^2(M)}^2
    =2F_2(u(t)).
\]
Since $F_2(u(t))\to0$, we conclude that
\begin{equation}\label{case2-uniform-hessian-vanishing}
    \lim_{t\to T}
    \|\nabla Du(t)\|_{L^\infty(M)}=0.
\end{equation}

We now prove convergence of the maps.
By lemma~\ref{energy decreasing for sesqui-harmonic map},
\[
    \int_0^T\int_M
    |\partial_tu|^2\,dv_g\,dt
    \leq CF_{\mathrm{ses}}(u_0)<\infty.
\]
Fix an isometric embedding
$N\hookrightarrow\mathbb R^\ell$.
For $0\leq s<t<T$, the Cauchy--Schwarz
inequality gives
\[
\begin{aligned}
\|u(t)-u(s)\|_{L^2(M)}
\leq
\int_s^t
\|\partial_\tau u\|_{L^2(M)}\,d\tau\leq
(t-s)^{1/2}
\left(
\int_s^t
\|\partial_\tau u\|_{L^2(M)}^2\,d\tau
\right)^{1/2}.
\end{aligned}
\]
Since $T<\infty$, it follows that
$u(t)$ is Cauchy in $L^2(M)$
as $t\to T$.
Hence there exists
$u_T\in L^2(M,\mathbb R^\ell)$
such that
\[
    u(t)\to u_T
    \qquad\text{in }L^2(M).
\]

By \eqref{case2-uniform-third-derivative}
and \eqref{case2-uniform-hessian-vanishing},
we have uniform $L^\infty$ bounds for
$\nabla^2Du(t)$ and $\nabla Du(t)$
for $t$ sufficiently close to $T$.
Moreover, Kato's inequality gives
\[
    \|D|Du(t)|\|_{L^\infty(M)}
    \leq \|\nabla Du(t)\|_{L^\infty(M)}.
\]
Together with the uniform Dirichlet-energy
bound and the compactness of $M$, this implies
\[
    \sup_{t_2<t<T}
    \|Du(t)\|_{L^\infty(M)}\leq C.
\]
Since $N$ is compact, the relations between
intrinsic and ambient covariant derivatives \eqref{case2-D3-estimate}
therefore yield
\[
    \sup_{t_2<t<T}
    \|u(t)\|_{W^{3,\infty}(M,\mathbb R^\ell)}
    \leq C.
\]

By the compact embedding
\[
    W^{3,\infty}(M,\mathbb R^\ell)
    \hookrightarrow\hookrightarrow
    C^2(M,\mathbb R^\ell),
\]
the family $\{u(t):t_2<t<T\}$ is
relatively compact in $C^2(M,\mathbb R^\ell)$.
Since $u(t)$ converges to $u_T$ in
$L^2(M,\mathbb R^\ell)$, every
$C^2$-convergent subsequence has the
same limit $u_T$.
Consequently,
\[
    u(t)\to u_T
    \qquad\text{in }C^2(M)
\]
as $t\to T$.
In particular, it is harmonic and hence
smooth by elliptic regularity.
\end{proof}

\begin{prop}\label{case2-limit-totally-geodesic}
Suppose that $v\in C^\infty(M,N)$ satisfies
\[
    F_2(v)=0.
\]
Then $v$ is totally geodesic. Moreover,
$\ker Dv$ is a holonomy-invariant subbundle
of $TM$, and $Dv$ has constant rank.
Furthermore, $v$ factors as
\[
    M
    \xrightarrow{\;\pi\;}
    B
    \xrightarrow{\;\iota\;}
    N,
\]
where $\pi$ is a totally geodesic Riemannian
submersion and $\iota$ is a totally geodesic
immersion.
\end{prop}

\begin{proof}
Since
\[
    F_2(v)=\frac12\int_M|\nabla Dv|^2\,dv_g=0,
\]
and $v$ is smooth, we have
\[
    \nabla Dv=0.
\]
Thus the fundamental form of $v$ vanishes,
and hence $v$ is totally geodesic.

Since $\nabla Dv=0$, the map $v$ is affine for the Levi-Civita
connections. By Vilms~\cite[Proposition~1.3]{vilms1970totally}, $\ker Dv$ is
a holonomy-invariant subbundle of $TM$.
In particular, $Dv$ has constant rank.
Since $M$ is compact and therefore complete,
the factorisation theorem of Vilms~\cite[Theorem~2.2]{vilms1970totally} implies that $v$ factors as a totally
geodesic Riemannian submersion followed
by a totally geodesic immersion.
\end{proof}

Finally, we consider the regime where
\[
    \liminf_{t\to T}E_0(u(t))=0.
\]

\begin{prop}\label{case3-constant-limit}
Let $u\in C^\infty(M\times[0,T),N)$,
where $T<\infty$, be a solution of
\eqref{general-sesqui-flow}. Suppose that
\[
    \liminf_{t\to T}E_0(u(t))=0.
\]
Then there exists a constant map
$u_T:M\to N$ such that
\[
    u(t)\longrightarrow u_T
    \qquad\text{in }L^2(M)
    \quad\text{as }t\to T.
\]
\end{prop}

\begin{proof}
By assumption, there exists a sequence
$t_j\to T$ such that
\[
    \int_M|Du(t_j)|^2\,dv_g\to0.
\]
Identifying $N$ with an isometrically
embedded submanifold of $\mathbb R^k$,
the Poincar\'e inequality gives
\[
    \left\|
    u(t_j)-\fint_Mu(t_j)\,dv_g
    \right\|_{L^2(M)}
    \leq C\|Du(t_j)\|_{L^2(M)}
    \to0.
\]
Since $N$ is compact, the averages are
bounded in $\mathbb R^k$. Passing to a
subsequence, we may assume that
\[
    \fint_Mu(t_j)\,dv_g\to a
\]
for some $a\in\mathbb R^k$.
Consequently,
\[
    u(t_j)\to a
    \qquad\text{in }L^2(M).
\]
Since each $u(t_j)$ takes values in the
closed submanifold $N$, we have $a\in N$.

On the other hand, by
Lemma~\ref{energy decreasing for sesqui-harmonic map},
\[
    \int_0^T\int_M
    |\partial_tu|^2\,dv_g\,dt<\infty.
\]
Hence, for $0\leq s<t<T$,
\[
\begin{aligned}
\|u(t)-u(s)\|_{L^2(M)}
&\leq (t-s)^{1/2}
\left(
    \int_s^t\int_M
    |\partial_\tau u|^2\,dv_g\,d\tau
\right)^{1/2}.
\end{aligned}
\]
Since $T<\infty$, it follows that
$u(t)$ is Cauchy in $L^2(M)$ as $t\to T$.
By uniqueness of the limit, we conclude
that
\[
    u(t)\to a
    \qquad\text{in }L^2(M)
    \quad\text{as }t\to T.
\]
Thus $u_T\equiv a$ is the required
constant map.
\end{proof}

We conclude this Regime by showing that the
vanishing of the Dirichlet energy can be
excluded under certain topological assumptions
on the initial map. More precisely, if the
pullback by $u_0$ of a closed $1$-form or
$2$-form represents a nonzero de Rham
cohomology class, then the Dirichlet energy
admits a uniform positive lower bound
throughout the smooth evolution.
Unlike Proposition~\ref{prop:H3-lower-bound},
this conclusion is independent of the
behaviour of $F_2$. In particular, neither
the convergence of $F_2(u(t))$ to zero nor
a uniform upper bound for $F_2$ is required.
We establish this result in the following
proposition. More general topological
obstructions to the vanishing of the
Dirichlet energy can be obtained from
White's results
\cite{white1988homotopy}.

\begin{prop}\label{prop:H1-H2-lower-bound}
Suppose that $u_0:M\to N$ is a smooth
map for which there exists a closed $k$-form
$\omega\in\Omega^k(N)$, with $k\in\{1,2\}$, such that
\[
    [u_0^*\omega]\neq0
    \qquad\text{in }H^k_{\mathrm{dR}}(M).
\]
Let $u:M\times[0,T)\to N$ be any smooth homotopy with
$u(\cdot,0)=u_0$. Then there exists a constant $c>0$,
depending only on $u_0$, $\omega$, and the metrics,
such that
\[
    \int_M|Du(t)|^2\,dv_g\geq c
\]
for every $t\in[0,T)$. In particular,
\[
    E_0(u(t))\geq\frac{c}{2}>0.
\]
\end{prop}

\begin{proof}
Since $\omega$ is closed and $u(t)$ is smoothly homotopic
to $u_0$, homotopy invariance of de Rham cohomology gives
\[
    [u(t)^*\omega]=[u_0^*\omega]
    \qquad\text{in }H^k_{\mathrm{dR}}(M)
\]
for every $t\in[0,T)$.

Let $H$ be the unique harmonic representative
of the nonzero cohomology class
$[u_0^*\omega]$. In particular,
\[
    H\neq0,\qquad dH=0,\qquad d^*H=0.
\]

Since $[u(t)^*\omega]=[H]$, there exists
$\beta_t\in\Omega^{k-1}(M)$ such that
\[
    u(t)^*\omega=H+d\beta_t.
\]
Taking the $L^2$-inner product with $H$
and using the fact that $d^*H=0$, we obtain
\[
\begin{aligned}
0<\|H\|_{L^2(M)}^2
&=\int_M
\langle u(t)^*\omega,H\rangle_g\,dv_g\\
&\leq
\|H\|_{L^\infty(M)}
\int_M|u(t)^*\omega|\,dv_g.
\end{aligned}
\]

Since $N$ is compact and $\omega$ is smooth, there
exists a constant $C_\omega>0$ such that
\[
    |u(t)^*\omega|
    \leq C_\omega|Du(t)|^k.
\]
Consequently,
\begin{equation}\label{eq:pullback-topological-bound}
    0<\|H\|_{L^2(M)}^2
    \leq C_\omega\|H\|_{L^\infty(M)}
          \int_M|Du(t)|^k\,dv_g.
\end{equation}

We now distinguish the two cases.

\noindent\textit{Case $k=1$.}
By \eqref{eq:pullback-topological-bound} and
the Cauchy--Schwarz inequality,
\[
\begin{aligned}
    \|H\|_{L^2(M)}^2
    &\leq C_\omega\|H\|_{L^\infty(M)}
           \int_M|Du(t)|\,dv_g\\
    &\leq C_\omega\|H\|_{L^\infty(M)}
           \operatorname{Vol}(M)^{1/2}
           \left(\int_M|Du(t)|^2\,dv_g\right)^{1/2}.
\end{aligned}
\]
Therefore,
\[
    \int_M|Du(t)|^2\,dv_g
    \geq
    \frac{\|H\|_{L^2(M)}^4}
    {C_\omega^2\|H\|_{L^\infty(M)}^2
     \operatorname{Vol}(M)}
    =:c_1>0.
\]

\noindent\textit{Case $k=2$.}
By \eqref{eq:pullback-topological-bound},
\[
    \|H\|_{L^2(M)}^2
    \leq C_\omega\|H\|_{L^\infty(M)}
          \int_M|Du(t)|^2\,dv_g.
\]
Thus,
\[
    \int_M|Du(t)|^2\,dv_g
    \geq
    \frac{\|H\|_{L^2(M)}^2}
    {C_\omega\|H\|_{L^\infty(M)}}
    =:c_2>0.
\]

In either case, there exists a constant $c>0$,
independent of $t$, such that
\[
    \int_M|Du(t)|^2\,dv_g\geq c.
\]
Hence
\[
    E_0(u(t))
    =\frac12\int_M|Du(t)|^2\,dv_g
    \geq\frac{c}{2}>0
\]
for every $t\in[0,T)$.
\end{proof}

\begin{proof}[Proof of Theorem~\ref{main-alternatives}]
The existence of a maximal smooth solution
follows from the short-time existence
and uniqueness theory for
\eqref{general-sesqui-flow}
in the nondegenerate regime.

If $T=\infty$, the first alternative holds.
Suppose therefore that $T<\infty$.

We claim that
\[
    \liminf_{t\to T}E_0(u(t))=0
    \quad\text{or}\quad
    \liminf_{t\to T}F_2(u(t))=0.
\]
Indeed, suppose otherwise. Then both energies
are bounded below by positive constants
for all $t$ sufficiently close to $T$.
By Lemma~\ref{case2-energy-bound},
$E_0(u(t))$ is uniformly bounded above.
Moreover, since
\[
    E_0(u(t))F_2(u(t))
    =F_{\mathrm{ses}}(u(t))^2
    \leq F_{\mathrm{ses}}(u_0)^2,
\]
the positive lower bound for $E_0(u(t))$
implies a uniform upper bound for
$F_2(u(t))$ near $T$.
Thus both energies remain bounded above
and below by positive constants as
$t\to T$.

By Theorem~\ref{higher regularity of sesquiharmonic map flow},
the solution extends smoothly beyond $T$,
contradicting the maximality of $T$.
This proves the claim.

If
\[
    \liminf_{t\to T}F_2(u(t))=0,
\]
the conclusions of the second alternative,
under the assumption that $u_0$ is not
null-homotopic, follow from
Proposition~\ref{prop:H3-lower-bound}
and Theorem~\ref{case2-no-concentration}.

If
\[
    \liminf_{t\to T}E_0(u(t))=0,
\]
Proposition~\ref{case3-constant-limit}
implies that $u(t)$ converges in $L^2(M)$
to a constant map as $t\to T$.
Moreover, Proposition~\ref{prop:H1-H2-lower-bound}
shows that this alternative is excluded
when the pullback by $u_0$ of a closed
$1$-form or $2$-form represents a nonzero
de Rham cohomology class.

Hence the stated alternatives exhaust
all possibilities, which completes
the proof.
\end{proof}

\section*{Declarations}
This work was supported by the Engineering and Physical Sciences Research Council [grant number EB-MA1EPZ]

\end{document}